\pdfoutput=1

\documentclass[11pt,reqno]{amsart}
\usepackage[T1]{fontenc}
\usepackage[utf8]{inputenc}
\usepackage{lmodern}
\InputIfFileExists{glyphtounicode-cmr.tex}{}{}
\usepackage[a4paper,margin=30mm]{geometry}
\usepackage{amsmath,amssymb,amsthm,mathtools}
\usepackage{booktabs,array,enumitem,microtype,xcolor}
\usepackage{graphicx,float}
\usepackage[colorlinks=true,linkcolor=blue!50!black,citecolor=blue!50!black,urlcolor=blue!50!black]{hyperref}

\newtheorem{theorem}{Theorem}[section]
\newtheorem{proposition}[theorem]{Proposition}
\newtheorem{lemma}[theorem]{Lemma}
\newtheorem{corollary}[theorem]{Corollary}
\theoremstyle{remark}

\numberwithin{equation}{section}
\newcommand{\M}{\mathcal M}
\newcommand{\T}{\mathcal T}
\newcommand{\R}{\mathbb R}
\newcommand{\C}{\mathbb C}
\newcommand{\Z}{\mathbb Z}
\newcommand{\CP}{\mathbb{CP}}
\newcommand{\Prob}{\mathbb{P}}
\newcommand{\HH}{\mathbb H}
\newcommand{\lfv}{\mathrm{lf}}
\newcommand{\Lip}{\mathrm{Lip}}
\newcommand{\orb}{\mathrm{orb}}
\newcommand{\eff}{\mathrm{eff}}
\newcommand{\norm}[1]{\lVert #1\rVert}
\newcommand{\pair}[2]{\langle #1,#2\rangle}
\newcommand{\Alt}{\operatorname{Alt}}
\newcommand{\Or}{\operatorname{Or}}
\newcommand{\sgn}{\operatorname{sgn}}
\newcommand{\Out}{\operatorname{Out}}
\newcommand{\id}{\mathrm{id}}
\newcommand{\E}{\mathbb{E}}
\newcommand{\dd}{\mathrm d}
\AtBeginDocument{%
  \begingroup
    \footnotesize\fontencoding{OT1}\selectfont
    \normalfont\normalsize
    \global\normalparindent=4\fontdimen2
  \endgroup
  \parindent=\normalparindent
  \listparindent=\normalparindent
}
\setlist{listparindent=\normalparindent}
\setlist[enumerate]{label=\textup{(\roman*)},leftmargin=2.1em}
\setlist[itemize]{leftmargin=1.8em}
\hypersetup{pdftitle={Locally finite and Lipschitz simplicial volumes of moduli spaces of curves},pdfauthor={Xiaojun Lai and Xueyuan Wan}}

\title[Locally finite and Lipschitz simplicial volumes]{Locally finite and Lipschitz simplicial volumes of moduli spaces of curves}
\author{Xiaojun Lai}
\address{Xiaojun Lai: School of Mathematical Sciences, Chongqing University of Technology, Chongqing 400054, China}
\email{xiaojun\_lai@stu.cqut.edu.cn}

\author{Xueyuan Wan}
\address{Xueyuan Wan: Mathematical Sciences Research Center, Chongqing University of Technology,
Chongqing 400054, China}
\email{xwan@cqut.edu.cn}

\date{}
\makeatletter
\@namedef{subjclassname@2020}{\textup{2020} Mathematics Subject Classification}
\makeatother

\begin{document}
\begin{abstract}
We study the locally finite and Lipschitz simplicial volumes of the
moduli spaces of curves. We obtain
\mbox{\(12\le\|\M_{0,5}\|_{\lfv}<\infty\)}, settling the two cases
\((0,5)\) and \((1,2)\) left open by Ji. The Lipschitz orbifold
simplicial volume is positive and finite for the Teichm\"uller
metric in every stable type. On \(\M_{0,6}\) it vanishes for another
complete metric of finite volume. We also prove that every torsion-free
subgroup of finite index in \(\Out(F_r)\), \(r\ge3\), has simplicial
volume zero in Ji's sense. The Lipschitz spectrum of open manifolds
is \([0,\infty]\) in each dimension at least four. This answers the
first part of a question of Heuer and L\"oh.
\end{abstract}
\maketitle

\section{Introduction}\label{sec:intro}

An important problem in the geometry of moduli spaces of Riemann
surfaces is to determine when their simplicial volume vanishes.
One motivation for studying this problem comes from a theorem of
Gromov and Thurston \cite[\S0.3]{Gromov}. If a complete oriented
Riemannian manifold of dimension at least two has finite volume and
its sectional curvature is pinched between two negative constants,
then its simplicial volume is positive. It follows that no finite
manifold cover of a moduli space admits such a metric if the locally
finite orbifold simplicial volume of the moduli space vanishes
\cite[Corollary~6.9]{Ji}.

For Riemann surfaces of genus \(g\) with \(n\) punctures, Ji made a
systematic study of this problem \cite[Theorems~1.1 and~6.1]{Ji}.
Among the moduli spaces of positive dimension, only the two cases
\((g,n)=(0,5)\) and \((1,2)\) were left open \cite[p.~431]{Ji}.
In this paper, we prove that in both cases the locally finite
orbifold simplicial volume is positive and finite. This completes
Ji's classification.

In fact, it suffices to consider five points on the Riemann sphere.
We denote by \(\M_{g,n}\) the moduli space of smooth curves of genus
\(g\) with \(n\) ordered marked points and by \(\M_{g,[n]}\) the
corresponding moduli space with unordered marked points. Set
\[
 P=\M_{0,4}=\CP^1\setminus\{0,1,\infty\},\qquad M=\M_{0,5}.
\]
Since \(M\) is a common finite orbifold cover of \(\M_{0,[5]}\) and
\(\M_{1,[2]}\) (see Proposition~\ref{pr:quot}), we need only show that
\(0<\|M\|_{\lfv}<\infty\).

By fixing three of the five points at \(0,1,\infty\), we have
\(M=(P\times P)\setminus\Delta\), where \(\Delta\) denotes the diagonal.
It is natural to ask whether one can obtain a lower bound for the
simplicial volume of this space from that of the product. If the two
remaining points tend to the same point of \(P\), the corresponding
point of \(M\) leaves every compact subset. Hence the inclusion
\(M\hookrightarrow P\times P\) is not proper, and we cannot use it
to push forward the locally finite fundamental class of \(M\).

Let us recall the definition of simplicial volume. Let \(N\) be a
connected oriented manifold without boundary. We take real coefficients
and use the complex orientation on moduli spaces. Let
\(z=\sum_\sigma t_\sigma\sigma\) be a locally finite fundamental cycle
of \(N\), i.e., each compact subset meets only finitely many simplices
in the support of \(z\). Following Gromov \cite[\S0.2]{Gromov}, we set
\[
 \|z\|_1=\sum_\sigma |t_\sigma|,\qquad
 \|N\|_{\lfv}=\inf_z\|z\|_1 .
\]
Here the infimum is taken over all such cycles. We call \(z\)
\emph{summable} if \(\|z\|_1<\infty\). For any bounded cocycle \(b\)
of degree \(\dim N\), the series
\(\pair{b}{z}=\sum_\sigma t_\sigma b(\sigma)\) then converges
absolutely. For a fixed \(z\) its sum depends only on the bounded
cohomology class of \(b\). To obtain a positive lower bound on
\(M\), it suffices to find such a class whose value on every
summable fundamental cycle \(z\) is one.

For this purpose we take the \(i\)-th marked point as the base point
of the sphere punctured at the other four points. The Nielsen action
\(\rho_i\) of \(\pi_1M\) on the ideal circle of the universal covering
disk defines a class \(u_i\in H_b^2(M;\R)\)
(see Section~\ref{sub:circles}). More precisely, it is the pullback
of \(\gamma=\Or/2\), where \(\Or\) is \(1\) on positively ordered
triples, \(-1\) on negatively ordered triples and zero on repetitions.
By taking the cup square of this class, we obtain the following result.

\begin{theorem}\label{th:five}
For every summable locally finite fundamental cycle \(z\) of \(M\),
\[
 \pair{u_i\smile u_i}{z}=1\quad(1\le i\le5).
\]
Moreover, \(12\le V:=\|M\|_{\lfv}<\infty\).
\end{theorem}

In fact, the absolute value of the alternating cup square of
\(\gamma\) is \(1/12\) on any five distinct points of the circle
\cite[proof of Proposition~1.4]{BM}. It follows from the first
assertion that \(1\le\|z\|_1/12\). We explain briefly how to compute
this cup square on a fundamental cycle.

By taking a small neighborhood of the ten boundary curves in
\(\overline{\M}_{0,5}\) and removing its interior, we obtain a compact
core \(W\) of \(M\). The boundary \(Y\) is obtained by gluing ten
circle bundles over pairs of pants along their boundary tori.
Let \(r:M\to W\) be the retraction which maps the end onto \(Y\).
Although \(r\) is not proper, we can still define \(r_*z\) as an
\(\ell^1\)-chain, since \(z\) is summable. Now only finitely many
simplices of \(z\) meet \(W\). We can therefore write
\[
 r_*z=c+w,\qquad \partial c=y=-\partial w ,
\]
where \(c\) is a finite relative fundamental chain of \((W,Y)\)
and \(w\) is a summable chain on \(Y\). By adding a finite chain
on \(Y\) to one of these chains and subtracting it from the other,
we can take any fundamental cycle \(y\) of \(Y\) as their common
boundary up to sign.

For a suitable choice of \(y\) and of a bounded representative
\(\omega\) of \(u_i^2|_W\), we shall prove that
\[
 \pair{u_i^2}{z}=\underbrace{\pair{\omega}{c}}_{=\,1}
                +\underbrace{\pair{\omega|_Y}{w}}_{=\,0}.
\]
To compute the first term, we use the fact that the image of \(u_i\)
in ordinary cohomology is zero. Thus we can write a representative
of \(u_i|_W\) as \(\delta Q\). By evaluating \(Q\) on the circle
fibers we obtain ten numbers which satisfy a system of linear
equations. The matrix of this system is just the intersection matrix
of the ten boundary curves. The value of the first term follows
from \eqref{eq:fiber} and \eqref{eq:pair-values}.

There is a difficulty in applying the same argument to the second
term, since \(Q\) need not be bounded and \(w\) may have infinitely
many terms. Consider the tree formed by the lifts of the pieces of
\(Y\) to its universal cover. By cutting the paths in this tree at
random, we show that in the pairing with \(w\) we may replace
\(\omega|_Y\) by \(\delta k\), where \(k\) is bounded. For our choice
of \(y\) we have \(\pair{\delta k}{w}=-\pair{k}{y}=0\)
(see Section~\ref{sec:tree}).

As an application of Theorem~\ref{th:five}, we obtain the classification
of moduli spaces with positive simplicial volume. Here and in the
following we divide out the kernel of each group action and consider
the associated effective orbifold. Let \(\mathcal O\) be a connected
oriented orbifold admitting a connected manifold cover \(N\) of degree
\(q<\infty\). Following Ji \cite[Definition~2.12]{Ji}, we set
\[
             \|\mathcal O\|_{\lfv,\orb}=q^{-1}\|N\|_{\lfv}.
\]
One can also take the locally finite fundamental class of the
underlying space, called the coarse space, and consider its simplicial
volume. The following example shows that the two volumes may differ.

Let \(p_1,p_2\) be two distinct points of an elliptic curve \(E\).
The quotient by the involution \(p\mapsto p_1+p_2-p\) is a sphere
with four branch values. Since this involution interchanges
\(p_1,p_2\), their common image gives a fifth point on the sphere.
By ordering the four branch values we obtain a covering of degree
\(24\) by \(M\) \cite[\S3.4]{Schneps}. Hence the orbifold simplicial
volumes of \(\M_{1,2}\) and \(\M_{1,[2]}\) are both \(V/24\).
If we disregard the order of all five points, we get
\(\M_{0,[5]}\), whose orbifold simplicial volume is \(V/120\).
The simplicial volumes of the three coarse spaces are all zero
(see Proposition~\ref{pr:quot}). Combining this with Ji's theorem
\cite[Theorem~6.1]{Ji}, we obtain the following corollary.

\begin{corollary}\leavevmode\label{th:classification}
Among the positive-dimensional open moduli spaces in Ji's Theorem~1.1,
the locally finite orbifold simplicial volume is positive and finite
precisely for
\[
 (g,n)=(0,4),\quad(0,5),\quad(1,0),\quad(1,1),\quad(1,2),
\]
whether the marks are ordered or unordered. Here \((1,0)\) denotes
Ji's Teichm\"uller quotient. The locally finite simplicial volume of
the coarse space is zero for unordered marks. For ordered marks it
is positive precisely in types \((0,4)\) and \((0,5)\).
\end{corollary}

For a manifold \(N\) with a metric \(d\), one can also consider
the Lipschitz simplicial volume \cite[\S4.4]{Gromov},
\cite[Definition~1.3]{LS}. Here we take the infimum only over
fundamental cycles whose simplices have a common Lipschitz bound. More precisely, taking the standard simplex
to be regular of edge length one, we set
\[
 L_d(z)=\sup_{t_\sigma\ne0}\operatorname{Lip}_d(\sigma),\qquad
 \|(N,d)\|_{\Lip}=\inf_{L_d(z)<\infty}\|z\|_1 .
\]
Similarly, for a length metric \(d_{\mathcal O}\) given in orbifold
charts, we set \(\|(\mathcal O,d_{\mathcal O})\|_{\Lip,\orb}
=q^{-1}\|(N,d_N)\|_{\Lip}\), where \(d_N\) is the lifted metric.
The two orbifold simplicial volumes are independent of the choice
of the cover (see Section~\ref{sec:quot}).

Ji asked whether the Lipschitz orbifold simplicial volume is positive
for all \(g,n\) \cite[Question~7.1]{Ji}. For the Teichm\"uller metric
\(d_T\) we give an affirmative answer in every stable type. We denote
by \(L_n=\|(\M_{0,n},d_T)\|_{\Lip}\) the Lipschitz simplicial volume
of the moduli space of \(n\ge3\) ordered points on the sphere.

\begin{theorem}\label{th:metric}
If \(2g-2+n>0\), then
\[
            0<\norm{(\M_{g,n},d_T)}_{\Lip,\orb}<\infty .
\]
The same holds for \(\M_{g,[n]}\). In genus zero, with ordered marks,
\(\norm{(\M_{0,n},d_T)}_{\Lip}\ge 2^{n-3}\) for \(n\ge4\).
On \(\M_{0,6}\) there exists a smooth complete Riemannian metric \(h\)
of finite volume whose induced distance \(d_h\) satisfies
\(\|(\M_{0,6},d_h)\|_{\Lip}=0\).
\end{theorem}

In particular, \(L_6\ge8\), while \(\|\M_{0,6}\|_{\lfv}=0\).
Let us consider how the Lipschitz condition is used in the proof.
After fixing three points on the sphere, each of the remaining
\(n-3\) points gives a holomorphic map into \(P\). We take the
exterior product of the pullbacks of the hyperbolic area form by
these maps. In estimating the integral of this form on a finite
partial sum of a summable fundamental cycle, we get a boundary
term. It is here that we use the common Lipschitz bound to show
that this term tends to zero (see Proposition~\ref{pr:finite-estimate}).
For curves of higher genus we use the period map. To take account
of the marked points, we pass to a covering of the curve branched
at these points and consider the periods of the covering curve.

Let \(\Gamma\) be a torsion-free subgroup of finite index in the
mapping class group. Since Teichm\"uller space is contractible, its
quotient by \(\Gamma\) is a manifold model of \(B\Gamma\). It is
natural to ask whether one can define the simplicial volume of
\(\Gamma\) by using such a model. Note that if \(N\simeq B\Gamma\),
then \(N\times\R^k\simeq B\Gamma\) for any \(k\). For this reason
Ji considers only models of the least possible dimension
\cite[pp.~432--433]{Ji}.

More precisely, let \(\Gamma\) be a torsion-free group such that
\(B\Gamma\) admits a manifold model without boundary. Denote by
\(n_\Gamma\) the least dimension of such a model and by
\(\|\Gamma\|_{\mathrm{Ji}}\) the infimum of \(\|N\|_{\lfv}\) over
all models of this dimension. For a nonorientable manifold we take
half the simplicial volume of its orientation double cover. Recall
that a manifold is called \emph{tame} if it is homeomorphic to the
interior of a compact manifold with boundary. For the outer
automorphism group of the free group \(F_r\) of rank \(r\), we
obtain the following answer to Ji's Problem~7.5.

\begin{theorem}\label{th:outer}
If \(r\ge3\) and \(\Gamma\) is a torsion-free finite-index subgroup of \(\Out(F_r)\), then
\(n_\Gamma=4r-6\) and \(\norm\Gamma_{\mathrm{Ji}}=0\).
A tame oriented smooth manifold realizes this infimum.
\end{theorem}

The lower bound for \(n_\Gamma\) follows from a result of Bestvina,
Kapovich and Kleiner \cite{BKK}. To obtain the opposite inequality,
we take the quotient of the spine of reduced outer space by the
given subgroup. The dimension of this quotient is just half the dimension
we need. In Section~\ref{sec:outer} we thicken it to a compact manifold
with connected boundary. The inclusion of the boundary induces an
isomorphism on fundamental groups, so that Ji's vanishing criterion
applies to the interior.

The manifold so obtained and \(\M_{0,6}\) are both interiors of
compact smooth manifolds with boundary and have vanishing locally
finite simplicial volume. On each of them one can find a complete
Riemannian metric of finite volume for which the Lipschitz simplicial
volume also vanishes.

In fact, let \(N\) be the interior of a compact connected oriented
smooth manifold of dimension at least two with nonempty boundary.
If \(\|N\|_{\lfv}<\infty\), we choose fundamental cycles \(z_j\)
with \(\|z_j\|_1\to\|N\|_{\lfv}\). After modifying these cycles
without increasing their norms, we construct a single complete
metric \(h\) of finite volume such that \(L_{d_h}(z_j)<\infty\)
for each \(j\). The bound may depend on \(j\). It follows that the
two simplicial volumes coincide (Proposition~\ref{pr:metric}).

The point is to choose a proper function whose restriction to the
simplices of each cycle has a common Lipschitz bound. On a collar
of the boundary we can do this by a change of the normal coordinate
and a homotopy of the simplices. For an infinite connected sum
we take the function to be constant on each summand and let it
increase by one on each joining cylinder. Applying this construction
to the examples of Heuer and L\"oh, we obtain the Lipschitz analogue of their
Theorem~A (see \cite[Question~1.4]{HL}).

\begin{theorem}[The Lipschitz spectrum of open manifolds]\label{th:spectrum}
For each integer \(m\ge4\) and each \(r\in[0,\infty]\), there exist
a connected oriented open smooth \(m\)-manifold \(N\) and a complete
Riemannian metric \(h\) of finite volume on \(N\) such that
\[
                \|N\|_{\lfv}=\|(N,d_h)\|_{\Lip}=r .
\]
\end{theorem}

\begin{figure}[H]
\centering
\setlength{\unitlength}{1bp}
\newcommand{\prooflink}[5]{%
  \put(#1,#2){\hyperref[#5]{\makebox[#3\unitlength][l]{\rule{0pt}{#4\unitlength}}}}}
\begin{picture}(424,241)
  \put(0,0){\includegraphics[width=424bp]{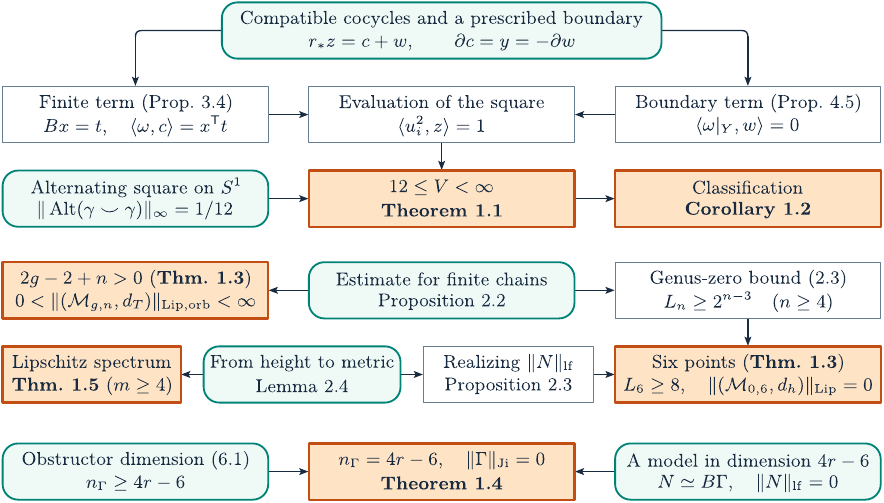}}
  \prooflink{107.66}{226.51}{103.18}{12.18}{lem:compatible}
  \prooflink{213.16}{226.51}{103.18}{12.18}{lem:prescribed}
  \prooflink{2.41}{173.66}{125.18}{24.68}{pr:periods}
  \prooflink{149.41}{173.66}{125.18}{24.68}{eq:pair-values}
  \prooflink{296.41}{173.66}{125.18}{24.68}{pr:boundary-value}
  \prooflink{2.41}{133.31}{125.18}{24.68}{eq:six-signs}
  \prooflink{149.41}{133.31}{125.18}{24.68}{th:five}
  \prooflink{296.41}{133.31}{125.18}{24.68}{th:classification}
  \prooflink{2.41}{89.31}{125.18}{24.68}{th:metric}
  \prooflink{149.41}{89.31}{125.18}{24.68}{pr:finite-estimate}
  \prooflink{296.41}{89.31}{125.18}{24.68}{eq:genus-zero-lip}
  \prooflink{2.41}{62.41}{83.18}{11.18}{lem:block-height}
  \prooflink{2.41}{48.91}{83.18}{11.18}{th:spectrum}
  \prooflink{98.91}{48.91}{92.18}{24.68}{lem:heightmetric}
  \prooflink{204.41}{62.41}{79.18}{11.18}{lem:collar-height}
  \prooflink{204.41}{48.91}{79.18}{11.18}{pr:metric}
  \prooflink{296.41}{48.91}{125.18}{24.68}{th:metric}
  \prooflink{2.41}{2.31}{125.18}{24.68}{eq:dimlower}
  \prooflink{149.41}{2.31}{125.18}{24.68}{th:outer}
  \prooflink{296.41}{2.31}{125.18}{24.68}{sec:outer}
\end{picture}
\caption{Structure of the proofs.}
\label{fig:proofs}
\end{figure}

Here an open manifold is a noncompact manifold without boundary.
The part of Question~1.4 concerning tame manifolds is discussed at
the end of Section~\ref{sub:spectrum}. Figure~\ref{fig:proofs}
summarizes the proofs.

\newpage

\section{The Lipschitz simplicial volume and the choice of metric}\label{sec:period}

Since \(\|\M_{0,6}\|_{\lfv}=0\), there are locally finite fundamental
cycles on \(\M_{0,6}\) of arbitrarily small norm. Does this remain
true if we require each cycle to be uniformly Lipschitz? The answer
depends on the metric. For the Teichm\"uller metric we shall prove
that every such cycle \(z\) satisfies \(\|z\|_1\ge8\), however large
\(L_{d_T}(z)\) may be. In Section~\ref{sub:realization} we shall
construct a complete metric of finite volume for which the answer
is affirmative.

We first prove the finiteness assertion of Theorem~\ref{th:metric}.

\begin{lemma}\label{lem:finite}
Let \(N\) be a finite manifold cover of \(\M_{g,n}\), where
\(2g-2+n>0\). Then \(\|(N,d_T)\|_{\Lip}<\infty\).
\end{lemma}

\begin{proof}
We may assume that \(\dim N>0\). Consider McMullen's metric on \(N\).
It is complete, has finite volume and has bounded sectional curvature
\cite[Theorem~1.1]{McM}. By a result of L\"oh and Sauer \cite[Corollary~1.9]{LS}, the Lipschitz simplicial
volume with respect to this metric is finite. Since the induced
distance is bi-Lipschitz equivalent to \(d_T\), the same fundamental
cycles occur in the two infima.
\end{proof}

In particular, \(V\le L_5<\infty\).

\subsection{An integral estimate for finite chains}\label{sub:integral}
In order to obtain a lower bound, we shall integrate a form of top
degree over a fundamental cycle. We first consider a finite chain,
since even for a cycle the boundary of a finite partial sum need
not be zero.

Let \(N\) be a connected oriented Riemannian \(2d\)-manifold without
boundary, \(d\ge1\). In the definition of \(\|N\|_{\Lip}\) we use the Riemannian distance.
For each \(1\le j\le d\), let \(X_j\) be a Hermitian symmetric space of noncompact
type with invariant K\"ahler form \(\omega_j\). Let \(F_j:\widetilde N\to X_j\) be a smooth Lipschitz
map with respect to the lifted metric. Assume that for each deck
transformation \(g\) there exists an isometry \(A_{j,g}\) of \(X_j\) such that
\[
 F_j\circ g=A_{j,g}\circ F_j,\qquad A_{j,g}^*\omega_j=\omega_j .
\]
It follows that \(g^*F_j^*\omega_j=F_j^*\omega_j\). Hence \(F_j^*\omega_j\) is the pullback of a two-form
\(\alpha_j\) on \(N\). Set \(\Omega=\alpha_1\wedge\cdots\wedge\alpha_d\).

Let \(B_j>0\) be an upper bound for the absolute value of the integral
of \(\omega_j\) over a triangle with geodesic sides. The existence of such a
bound was proved by Domic and Toledo \cite{DT} for Cartan types I, II and
III and by Clerc and {\O}rsted \cite[Introduction and Theorem~3.1]{CO} for all irreducible Hermitian
symmetric spaces of noncompact type. For a product we take the sum
of the bounds for the factors. In particular, for the disk of
curvature \(-1\) with its area form we can take \(B_j=\pi\).

\begin{proposition}\leavevmode\label{pr:finite-estimate}
For \(L>0\) there is a constant \(C(L)\), depending only on \(d\), \(L\),
\((X_j,\omega_j)\) and \(\operatorname{Lip}(F_j)\), such that every finite
\(2d\)-chain \(c\) of \(L\)-Lipschitz simplices satisfies
\begin{equation}\label{eq:finite-estimate}
 \left|\int_c\Omega\right|\le
 \left(\prod_{j=1}^d B_j\right)\|c\|_1+C(L)\|\partial c\|_1 .
\end{equation}
If \(N\) admits a summable uniformly Lipschitz locally finite fundamental
cycle, then \(N\) has finite Riemannian volume and
\begin{equation}\label{eq:integral-bound}
 \left|\int_N\Omega\right|\le
 \left(\prod_{j=1}^d B_j\right)\|N\|_{\Lip}.
\end{equation}
\end{proposition}

\begin{proof}
We first consider one of the factors and omit the index \(j\).
Since \(X\) is contractible, we can write \(\omega=\dd\theta\). Denote by \([x,y]\) the
oriented geodesic segment joining the two points and set
\[
 K(x,y)=\int_{[x,y]}\theta,\qquad
 T(x,y,z)=K(x,y)+K(y,z)+K(z,x).
\]
Note that the segment depends smoothly on its endpoints and
\(K(y,x)=-K(x,y)\). By Stokes' theorem, \(|T(x,y,z)|\le B\).

Let \(\sigma:\Delta^m\to N\) be a Lipschitz simplex. Choose a lift of this simplex and
set \(y=F\circ\widetilde\sigma\), \(x_a=y(e_a)\). We shall replace the pullback of the K\"ahler form
by a form depending only on the images of the vertices. For this
purpose, in barycentric coordinates \(t_0,\ldots,t_m\), set
\[
 \begin{aligned}
 A&=y^*\omega,\qquad
 D=\sum_{a,b}K(x_a,x_b)\,\dd t_a\wedge\dd t_b,\\
 \lambda&=y^*\theta-\dd\Bigl(\sum_a t_a K(x_a,y)\Bigr)
                -\sum_{a,b}t_a K(x_a,x_b)\,\dd t_b .
 \end{aligned}
\]
Here we take the exterior derivatives on \(\Delta^m\times X\) and then pull back
the forms by the Lipschitz graph \(t\mapsto(t,y(t))\). From the definition we have
\(\dd\lambda=A-D\).

We claim that these forms are independent of the choice of the
lift. In fact, if we replace \(\theta\) by \(\theta+\dd\phi\), we add \(\phi(y)-\phi(x)\) to \(K(x,y)\).
Since \(\sum_a t_a=1\), the form \(D\) is unchanged, and the change in \(\lambda\) is
\[
 \dd\phi(y)-\dd\Bigl(\phi(y)-\sum_a t_a\phi(x_a)\Bigr)
                    -\sum_b\phi(x_b)\,\dd t_b=0 .
\]
Now an isometry preserving \(\omega\) changes \(\theta\) by an exact form.
This proves the claim. Moreover, on the face opposite to \(e_a\),
both \(t_a\) and \(\dd t_a\) vanish. Thus the restriction of each form to
a face is the form defined on that face.

For \(m\le 2d\) and \(\operatorname{Lip}(\sigma)\le L\), the coefficients of the three forms are uniformly
bounded almost everywhere. To see this, note that \(\widetilde\sigma\) has the
same Lipschitz bound, since the length of the image of a segment
is unchanged on lifting. By a holomorphic isometry we may take
\(x_0\) to a fixed origin without changing \(\omega\). The image of \(y\)
is then contained in a fixed compact ball of radius \(L\operatorname{Lip}(F)\). The norms
of \(\theta,\omega\) are bounded on this ball and those of \(K\) and \(\dd_2K\) are bounded
on its square. The assertion follows since the differential of \(y\)
has norm at most \(L\operatorname{Lip}(F)\) almost everywhere.

We now take the exterior product. Since \(A_j,D_j\) are closed forms of
even degree, by replacing the factors successively we obtain
\[
 \begin{aligned}
 \Xi_\sigma&=\sum_{j=1}^d D_1\wedge\cdots\wedge D_{j-1}
       \wedge\lambda_j\wedge A_{j+1}\wedge\cdots\wedge A_d,\\
 \dd\Xi_\sigma&=\sigma^*\Omega-D_1\wedge\cdots\wedge D_d .
 \end{aligned}
\]
We apply Stokes' theorem to the graph in \(\Delta^{2d}\times\prod_j X_j\).
Write \(u\) for \((F_j\circ\widetilde\sigma)_{j=1}^d\) in global normal
coordinates on the factors. Its piecewise affine interpolants \(u_k\)
on shape-regular subdivisions of mesh tending to zero converge uniformly
and have uniformly bounded slopes. Fix a differentiability point \(x\)
of \(u\) outside the union of all lower-dimensional faces.
In the \(k\)-th subdivision let \(v_i\), \(\beta_i\) and \(h\) denote the
vertices, barycentric coordinates and diameter of the simplex containing \(x\).
Then
\[
 u(v_i)=u(x)+Du(x)(v_i-x)+r_i,\qquad \max_i\norm{r_i}=o(h).
\]
Since interpolation reproduces affine maps and \(\norm{\dd\beta_i}=O(h^{-1})\),
\[
 Du_k(x)-Du(x)=\sum_i r_i\otimes\dd\beta_i,\qquad
 \norm{Du_k(x)-Du(x)}\le Ch^{-1}\max_i\norm{r_i}=o(1).
\]
Thus \(Du_k\to Du\) almost everywhere by Rademacher's theorem.
The same argument on each face gives almost everywhere convergence
of the tangential derivatives.
Applying Stokes' theorem on the small simplices, cancelling the
integrals on the interior faces and taking the limit by dominated
convergence, we obtain
\[
 \int_\sigma\Omega=\int_{\Delta^{2d}}D_1\wedge\cdots\wedge D_d
          +\sum_{a=0}^{2d}(-1)^a\int_{\Delta^{2d-1}}\Xi_{\sigma d_a},
\]
where \(d_a\) is the inclusion of the face opposite to the vertex \(a\).
By the restriction property proved above, the last sum depends
linearly on \(\partial\sigma\). Thus, on summing over \(c\), we need only consider
the faces occurring in \(\partial c\). By the uniform bound on the coefficients,
the absolute value of their contribution is at most \(C(L)\|\partial c\|_1\).

It remains to estimate the first integral. Substituting
\(t_0=1-\sum_{a=1}^{2d}t_a\) and using the skew-symmetry of the geodesic integral, we have
\[
 D_j=2\sum_{1\le a<b\le2d}
    T_j(x_0^j,x_a^j,x_b^j)\,\dd t_a\wedge\dd t_b ,
 \qquad x_a^j=F_j\widetilde\sigma(e_a).
\]
A nonzero term in the exterior product corresponds to a choice of
one pair of indices in increasing order for each of the \(d\) factors,
with no index repeated. There are \((2d)!/2^d\) such choices. Since the volume
of the coordinate simplex is \(1/(2d)!\), we obtain
\[
 \left|\int_{\Delta^{2d}}D_1\wedge\cdots\wedge D_d\right|
 \le\frac1{(2d)!}\frac{(2d)!}{2^d}\,2^d\prod_jB_j=\prod_j B_j .
\]
Combining the two estimates gives \eqref{eq:finite-estimate}.

Now let \(z\) be a summable locally finite fundamental cycle with
Lipschitz bound \(L>0\). Denote by \(g\) the metric of \(N\). By L\"oh
and Sauer \cite[Proposition~4.4 and Corollary~4.5]{LS}, we have \(\int_z\dd V_g=\operatorname{vol}_g(N)<\infty\). To obtain the corresponding formula
for \(\Omega\), write \(\Omega=f\,\dd V_g\). Note that \(f\) is bounded since the maps \(F_j\)
are Lipschitz and the forms \(\omega_j\) are invariant. Take \(\epsilon>0\) such that
\(\epsilon\|f\|_\infty<1/2\). In real dimension \(2d\) the metric
\[
 g_\epsilon=(1+\epsilon f)^{1/d}g
 \quad\text{has volume form}\quad
 \dd V_{g_\epsilon}=\dd V_g+\epsilon\Omega .
\]
Since this metric is bi-Lipschitz equivalent to \(g\), we can apply
the same volume formula to \(z\) for both metrics. Subtracting the
two identities term by term, we get \(\int_z\Omega=\int_N\Omega\). Indeed, the integral on
the manifold converges absolutely since \(f\) is bounded, and each
of the two volume series converges absolutely by \cite[Proposition~4.4(1)]{LS}.

Let \(c_k\) be finite partial sums exhausting \(z\). Since \(\partial z=0\), we have
\[
 \|\partial c_k\|_1\le(2d+1)\|z-c_k\|_1\longrightarrow0 .
\]
Here it is important that the same constant \(C(L)\) works for all
the partial sums. Applying \eqref{eq:finite-estimate} to \(c_k\) and letting \(k\) tend to
infinity, we obtain the required estimate for the cycle. Taking
the infimum over \(z\) gives \eqref{eq:integral-bound}.
\end{proof}

\subsection{The marked period map}\label{sub:period}
Assume that \(2g-2+n>0\) and set \(d=3g-3+n=\dim_{\C}\T_{g,n}\). If \(d=0\), \(\M_{0,3}\) and its effective
unordered quotient are both points, of simplicial volume one.
If \(d=1\), the moduli spaces of types \((0,4)\) and \((1,1)\) have finite manifold
covers \(N\) which are hyperbolic surfaces of finite area. By the
formula for surfaces \cite[Example~4.1]{HL} and Lemma~\ref{lem:finite}, we have
\[
 0<-2\chi(N)=\|N\|_{\lfv}\le\|(N,d_T)\|_{\Lip}<\infty .
\]
The same conclusion holds for Ji's modular quotient of type \((1,0)\),
since it coincides with the effective orbifold of type \((1,1)\)
(see \cite[Remark~6.7]{Ji}).

We now consider the case \(d\ge2\). In order to apply the integral
estimate, we shall construct a holomorphic map
\[
 \T_{g,n}\xrightarrow{\,P_0\,}\T_h\xrightarrow{\,J\,}\mathfrak H_h,
 \qquad F=J\circ P_0 ,
\]
where \(J\) denotes the marked period map. We shall see that the
pullback of the K\"ahler form of Siegel space is positive definite
on a nonempty open set.

If \(n=0\), we take \(h=g\) and let \(\pi\) be the identity of \(S_g\),
so that \(P_0\) is the identity of \(\T_g\). If \(n>0\), let \(A\subset S_g\) denote
the set of marked points. The periods of the underlying compact
curve do not depend on the positions of the marked points.
For this reason we consider a covering \(\pi:S_h\to S_g\) branched over \(A\).

We give the construction of the covering. Regard each \(a\in A\) as a
cone point of order four, with local quotient map \(w\mapsto z=w^4\). The orbifold
Euler characteristic is
\[
 \chi_{\orb}(S_g,A)=2-2g-\sum_{a\in A}(1-1/4)=2-2g-3n/4<0 .
\]
It follows from Scott's classification \cite[Theorems~2.3 and~2.5]{Scott} that this orbifold
has a finite cover by a surface. Denote by \(G\) the orbifold
fundamental group and by \(H_0<G\) the subgroup corresponding to this
cover. Replacing \(H_0\) by its normal core
\(H=\ker(G\to\operatorname{Sym}(G/H_0))\), we obtain a regular orbifold covering of degree \(\ell=[G:H]\).
Since the covering surface has trivial isotropy, the map \(\pi:S_h\to S_g\)
has local degree four at every point over \(A\) and is unramified
elsewhere. By the Riemann--Hurwitz formula,
\[
 \#\pi^{-1}(a)=\ell/4,\qquad
 2-2h=\ell(2-2g)-n(\ell/4)(4-1)=\ell\,\chi_{\orb}(S_g,A)<0 .
\]
By pulling back the complex structure under \(\pi\) and forgetting
the ramification points on \(S_h\), we obtain a map of Teichm\"uller
spaces. Note that \(\pi^{-1}(A)\) is precisely the ramification set. Thus the
map \(P_0:\T_{g,n}\to\T_h\) is a holomorphic isometric embedding by \cite[Proposition~A.2]{BS}.
For instance, a simple pole of a quadratic differential at a marked
point disappears on pulling back,
\[
 \pi^*\!\left(\frac{(dz)^2}{z}\right)=16w^2(dw)^2 .
\]
We keep the topological marking of the covering surface in order
to define its periods.

Let \(C\) be a marked compact Riemann surface of genus \(h\). Under
the marking a fixed symplectic basis of \(H_1(S_h;\Z)\) gives a basis \((a_i,b_i)_{i=1}^h\)
of \(H_1(C;\Z)\) satisfying \(a_i\cdot b_j=\delta_{ij}\) and \(a_i\cdot a_j=b_i\cdot b_j=0\). By normalizing the holomorphic
one-forms on the \(a\)-cycles and taking their \(b\)-periods, we get
a matrix \(J(C)\) in Siegel upper half-space,
\[
 \int_{a_j}\eta_i=\delta_{ij},\qquad
 J(C)_{ij}=\int_{b_j}\eta_i,\qquad
 \mathfrak H_h=\{Z\in M_h(\C):Z^{\mathsf T}=Z,\ \operatorname{Im}Z>0\}.
\]
The symmetry of \(J(C)\) and the positive definiteness of its imaginary
part follow from the Riemann bilinear relations. For the holomorphic
Torelli map and its injectivity on moduli space, see \cite[Lecture~3, Theorems~3.3(2) and~3.1]{Hamen}.
For the period maps of finite covers see McMullen \cite[\S5]{McMJ}.
The variational formula in Proposition~4.1 of the same paper gives
the holomorphicity of the marked period map.

We claim that \(\max_{x\in\T_{g,n}}\operatorname{rank}_{\C}dF_x=d\). In fact, any \(Z\in\mathfrak H_h\)
determines a principally polarized abelian variety
\(\C^h/(\Z^h+Z\Z^h)\). By Torelli's theorem, the curves in \(J^{-1}(Z)\) are all isomorphic.
Since the markings of a fixed curve form an orbit of the finitely
generated mapping class group, \(J^{-1}(Z)\) is at most countable.
By the injection \(P_0:F^{-1}(Z)\hookrightarrow J^{-1}(Z)\), the fiber \(F^{-1}(Z)\) is also at most countable.

Let \(s\) be the maximum rank of \(dF\) over the complex numbers and
let \(x\) be a point at which it is attained. Then the rank is constant
in a neighborhood of \(x\). Indeed, if \(s>0\), a nonzero \(s\times s\) minor at \(x\) remains nonzero
in a neighborhood of this point. By the holomorphic constant rank
theorem, we have
\[
 \dim_{\C}(F^{-1}(F(x)),x)=d-s .
\]
If \(s<d\), the fiber would contain a complex disk, which contradicts
the countability of the fiber. Hence \(U=\{x:\operatorname{rank}_{\C}dF_x=d\}\) is a nonempty open set.

Let \(g_{\rm Siegel}\) be the invariant metric on \(\mathfrak H_h\) and \(\omega\) the associated
K\"ahler form. Since \((F^*g_{\rm Siegel})_x(v,v)=\|dF_xv\|_{\rm Siegel}^2\), the pullback metric is positive definite
at a point if and only if \(dF_x\) is injective there. It follows that
\[
 (F^*\omega)^d\ge0,\qquad (F^*\omega)^d|_U>0 .
\]

For the descent of \(F^*\omega\), let
\(\Pi=\operatorname{PMod}_{g,n}\) and \(I=\ker(\Pi\curvearrowright\T_{g,n})\).
For \(n=0\) put \(A=\varnothing\), \(H=G=\pi_1(S_g)\) and \(\ell=1\).
Since \(\Pi\) fixes the peripheral conjugacy classes \([c_a]\),
its outer action descends to the quotient
\[
 p:\pi_1(S_g\setminus A)\twoheadrightarrow
 G=\pi_1(S_g\setminus A)/\langle\!\langle c_a^4:a\in A\rangle\!\rangle,\qquad \Pi\longrightarrow\Out(G).
\]
As \(H\trianglelefteq G\), every \(K\in\Pi\cdot H\) is normal of index \(\ell\).
The coset action gives
\[
 K=\ker(G\curvearrowright G/K),\qquad
 \#(\Pi\cdot H)\le\#\operatorname{Hom}(G,\mathfrak S_\ell)
                      \le(\ell!)^{2g+n}.
\]

Write \(S_{g,k}\) for \(S_g\) with \(k\) punctures and set
\[
 \Pi_k[3]=\ker\bigl(\operatorname{PMod}_{g,k}\longrightarrow
                 \operatorname{Aut}H_1(S_g;\Z/3)\bigr).
\]
The initial groups
\[
 \Pi_{k_0}[3]\cong
 \begin{cases}
   \operatorname{Mod}_g[3] & g\ge2,\quad k_0=0,\\
   \ker\bigl(\mathrm{SL}_2(\Z)\to\mathrm{SL}_2(\Z/3)\bigr) & g=1,\quad k_0=1,\\
   1 & g=0,\quad k_0=3
 \end{cases}
\]
are torsion-free. Since the action on \(H_1(S_g;\Z/3)\) factors through
the forgetful map, the Birman exact sequence restricts to
\[
 1\longrightarrow\pi_1(S_{g,k})\longrightarrow\Pi_{k+1}[3]
 \longrightarrow\Pi_k[3]\longrightarrow1
       \qquad(k_0\le k<n).
\]
Induction on \(k\) now gives torsion-freeness of \(\Pi_n[3]\), since each
kernel is a torsion-free surface group
\cite[\S2.2, Theorem~4.6, Proposition~6.7 and
Theorem~6.9]{FM}.
Set
\[
 \Gamma=\Pi_n[3]\cap\operatorname{Stab}_{\Pi}(H),\qquad
 [\Pi:\Gamma]\le[\Pi:\Pi_n[3]]\,\#(\Pi\cdot H)<\infty .
\]
Since point stabilizers in \(\Pi\) are finite, \(\Gamma\) acts freely on \(\T_{g,n}\).

For \(\gamma=[f]\in\Gamma\), the normal covering subgroup satisfies
\(f_*(p^{-1}(H))=p^{-1}(H)\).
Thus \(f\) lifts over \(S_g\setminus A\), and the lift extends across \(\pi^{-1}(A)\).
Writing \(\widetilde\gamma=[\widetilde f]\), we obtain
\[
 \pi\circ\widetilde f=f\circ\pi
 \quad\Longrightarrow\quad
 P_0\circ\gamma=\widetilde\gamma\circ P_0,\qquad
 J\circ\widetilde\gamma=A_{\widetilde\gamma}\circ J,
\]
where \(A_{\widetilde\gamma}\) is the holomorphic isometry of \(\mathfrak H_h\)
induced by the change of symplectic basis. Any other lift is
\(D\circ\widetilde f\) with \(D\in\operatorname{Deck}(\pi)\).
Since \(D\circ P_0=P_0\), we have, independently of the lift,
\[
 F\circ\gamma=J\circ\widetilde\gamma\circ P_0=A_{\widetilde\gamma}\circ F,\qquad
 \gamma^*(F^*\omega)=F^*(A_{\widetilde\gamma}^*\omega)=F^*\omega .
\]
Thus \(F^*\omega=\rho^*\alpha\) for some two-form \(\alpha\) on \(N=\Gamma\backslash\T_{g,n}\), where \(\rho:\T_{g,n}\to N\) is the
quotient map. Here the two covering degrees are given by
\[
 \deg_{\eff}(N\to\M_{g,n})=q=[\Pi/I:\operatorname{im}(\Gamma\to\Pi/I)],
 \qquad \deg(S_h\xrightarrow{\ \pi\ }S_g)=\ell\quad(n>0).
\]

Denote by \(\kappa\) the infinitesimal Kobayashi norm and by \(d_{\rm Mc}\) the
distance induced by McMullen's metric \(g_{\rm Mc}\) \cite{McM}. By Royden's
theorem \cite{RoydenT}, \(\kappa_{\T_{g,n}}\) coincides with the Teichm\"uller norm
(see also, for \(n>0\), \cite[\S5.1, p.~58]{EK}). By the decreasing property of the
Kobayashi metric under holomorphic mappings, we have
\[
 \|dF_xv\|_{\rm Siegel}\le C\,\kappa_{\mathfrak H_h}(dF_xv)
 \le C\,\kappa_{\T_{g,n}}(v)=C\|v\|_T\le C C'\|v\|_{\widetilde g_{\rm Mc}}.
\]
Here the first inequality follows by comparing the two norms at
one point and using the homogeneity of Siegel space. The last one
follows from the comparison of the Teichm\"uller metric with the
lift \(\widetilde g_{\rm Mc}\) of McMullen's metric. In particular, \(F\) is Lipschitz
with respect to \(\widetilde g_{\rm Mc}\). The distances \(d_{\rm Mc}\) and \(d_T\) give the same
uniformly Lipschitz cycles. Let \(B\) be the bound for the integrals
of \(\omega\) over geodesic triangles. Applying \eqref{eq:integral-bound} to \(d\) copies of
\(F\) and dividing by the effective degree \(q\), we get
\[
 0<\frac{1}{qB^d}\int_N\alpha^d
 \le\frac{1}{q}\|(N,d_{\rm Mc})\|_{\Lip}
 =\|(\M_{g,n},d_T)\|_{\Lip,\orb}<\infty .
\]
In fact, \(\alpha^d\) is positive on \(\rho(U)\) and has bounded comass, and
\(N\) has finite volume. The last inequality follows from
Lemma~\ref{lem:finite}. The assertion for unordered marked points follows by
multiplicativity under finite orbifold coverings.

In the case of genus zero we can give an explicit lower bound.
Fix three of the ordered points at \(0,1,\infty\) and equip \(P=\M_{0,4}\) with its
complete metric of curvature \(-1\). Denote its area form by \(dA_P\).
By the Gauss--Bonnet formula, \(\int_P dA_P=2\pi\). Set \(d=n-3\ge1\) and \(D=\bigcup_{i<j}\{x_i=x_j\}\subset P^d\).
The coordinate projections of \(\M_{0,n}=P^d\setminus D\) lift to maps of the universal
cover into the disk. Each lift is equivariant for the induced
homomorphism of fundamental groups and is Lipschitz with respect
to McMullen's metric by the same contraction property as above.
For the disk of curvature \(-1\) the area of a geodesic triangle
is bounded by \(\pi\). Since the diagonals have measure zero,
by applying \eqref{eq:integral-bound} with McMullen's metric and
using Fubini's theorem we obtain
\begin{equation}\label{eq:genus-zero-lip}
 \|(\M_{0,n},d_T)\|_{\Lip}
 \ge \pi^{-d}\int_{P^d\setminus D}\bigwedge_{i=1}^d\mathrm{pr}_i^*dA_P
 =\left(\frac{\int_P dA_P}{\pi}\right)^d=2^{\,n-3}.
\end{equation}

The proof of positivity also applies to any complete K\"ahler metric
compatible with the complex structure and having Ricci curvature
bounded from below. In fact, the holomorphic sectional curvature of
Siegel space is negative. By homogeneity it suffices to consider
the unit tangent vectors at one point, so the curvature is bounded
from above by a negative constant. Applying Royden's Schwarz lemma
\cite[Theorem~1]{RoydenS} on the universal cover, we obtain a uniform bound for the
operator norm of \(dF\). For \(d\ge2\), if the manifold cover admits a
summable uniformly Lipschitz fundamental cycle, Proposition~\ref{pr:finite-estimate}
gives the finiteness of its Riemannian volume and the positive
lower bound in \eqref{eq:integral-bound} with \(\Omega=\alpha^d\). Otherwise the Lipschitz simplicial
volume is infinite. For \(d\le1\) the positivity follows already from
that of the locally finite simplicial volume.

\subsection{Realizing the locally finite simplicial volume}\label{sub:realization}
Let \(N\) be a smooth open manifold. We denote by \(\mathcal G(N)\)
the set of smooth complete Riemannian metrics of finite volume on
\(N\) and write \(L_h(z)=L_{d_h}(z)\) for the Lipschitz bound with
respect to the metric \(h\). For a connected oriented \(N\), by
restricting the infimum to fundamental cycles satisfying
\(L_h(z)<\infty\), we have \(\|N\|_{\lfv}\le\|(N,d_h)\|_{\Lip}\).
One may ask whether the metric can be chosen so that equality holds.

\begin{proposition}[Metric realization on smooth interiors]\label{pr:metric}
Let \(N=\operatorname{int}W\), where \(W\) is a compact connected oriented
smooth \(m\)-manifold with nonempty boundary and \(m\ge2\). If
\(\|N\|_{\lfv}<\infty\), then
\[
 \|N\|_{\lfv}=\min_{h\in\mathcal G(N)}\|(N,d_h)\|_{\Lip}.
\]
\end{proposition}

To prove the proposition, we have to find one metric for a sequence
of fundamental cycles \(z_j\) whose norms tend to the simplicial
volume. The Lipschitz bound \(L_h(z_j)\) may depend on the cycle.
We first show that it suffices to bound the Lipschitz constants of
a single proper function on the simplices of each cycle. We shall
then construct such a function by changing the coordinate on a collar
of the boundary.

\begin{lemma}[A metric for a prescribed height]\label{lem:heightmetric}
Let \(N\) be a smooth open \(m\)-manifold, \(m\ge2\). Fix a smooth
Riemannian metric \(g_0\) on \(N\) (neither completeness nor finite volume
is assumed) and a smooth proper function \(u:N\to[0,\infty)\).
Let \((z_j)_{j\in J}\) be a family of locally finite chains on \(N\),
where \(J\subseteq\{1,2,\ldots\}\) may be empty. Suppose that for each \(j\in J\),
\[
 \operatorname{Lip}_{g_0}(\sigma)<\infty\quad(\sigma\in\operatorname{supp}z_j),
 \qquad H_j:=\sup_{\sigma\in\operatorname{supp}z_j}
        \operatorname{Lip}(u\circ\sigma)<\infty .
\]
Then some \(h\in\mathcal G(N)\) satisfies \(L_h(z_j)<\infty\) for all \(j\in J\).
\end{lemma}
\begin{proof}
For any \(j\in J\), set
\(\mathcal L_j(y)=\sup\{\operatorname{Lip}_{g_0}(\sigma):
 \sigma\in\operatorname{supp}z_j,\ y\in\operatorname{im}\sigma\}\),
where \(\sup\varnothing=0\). Since each compact subset meets only
finitely many simplices of the chain, \(\mathcal L_j\) is bounded
on each compact subset. Let \((\psi_i)_{i\ge1}\) be a locally finite
smooth partition of unity with the respective supports contained in
relatively compact open sets \(U_i\). Denote the volume element of
the given metric by \(dV_0\) and set \(w=1+|du|_{g_0}\).
We can choose \(0<a_i\le1\) such that
\[
 a_i\sup_{\overline U_i}\mathcal L_j\le1\quad(j\in J,\ j\le i),\qquad
 a_i^{m-1}\int_{U_i}w\,dV_0\le2^{-i}.
\]
In fact, only finitely many \(j\) occur for each \(i\), and the
exponent in the second inequality is positive. Set
\(\lambda=\sum_i a_i\psi_i\). For any fixed \(j\in J\), outside
the compact set \(\bigcup_{i<j}\overline U_i\) only the terms with
\(i\ge j\) occur in this sum. Hence \(\lambda\mathcal L_j\le1\)
there. By the convexity of \(t^{m-1}\) and the fact that
\(0<\lambda\le1\), we obtain
\begin{equation}\label{eq:height-factor}
 B_j:=\sup_N\lambda \mathcal L_j<\infty,\qquad
 \int_N\lambda^{m-1}w\,dV_0
 \le\sum_i a_i^{m-1}\int_{U_i}w\,dV_0\le1 .
\end{equation}

We now take \(h=du\otimes du+\lambda^2g_0\). Since
\(|du(v)|\le |v|_h\), the closed \(h\)-ball of radius \(R\)
about \(x\) is contained in the compact set \(\{u\le u(x)+R\}\).
Thus \(h\) is complete. Moreover, by taking a \(g_0\)-orthonormal
frame in which \(du\otimes du\) is diagonal, we have
\[
 dV_h=\lambda^{m-1}\sqrt{\lambda^2+|du|_{g_0}^2}\,dV_0
 \le\lambda^{m-1}w\,dV_0 .
\]
It follows that \(h\in\mathcal G(N)\) by \eqref{eq:height-factor}.

For any \(j\in J\) and \(\sigma\in\operatorname{supp}z_j\), let
\(s:[0,1]\to\Delta^k\) be the affine parametrization of the segment
joining two given points of the simplex. Then \(\gamma=\sigma\circ s\)
is absolutely continuous. From the definition of the metric and the
two bounds above, we have almost everywhere
\[
 |\dot\gamma|_h^2=|(u\circ\gamma)'|^2
     +\lambda(\gamma)^2|\dot\gamma|_{g_0}^2
 \le (H_j^2+B_j^2)|s'|^2 .
\]
By integration along the segment we get \(L_h(z_j)\le\sqrt{H_j^2+B_j^2}\).
\end{proof}

For a connected oriented \(N\) with \(v=\|N\|_{\lfv}<\infty\),
the lemma gives a necessary and sufficient condition for the two
simplicial volumes to agree for some complete metric of finite volume.
Indeed, suppose that \(u\) and \((z_j)_{j\ge1}\) satisfy the hypotheses
of Lemma~\ref{lem:heightmetric} and that \([z_j]=[N]\) and
\(\|z_j\|_1\to v\). Then for the metric given by the lemma we have
\(v\le\|(N,d_h)\|_{\Lip}\le\lim_j\|z_j\|_1=v\).

Conversely, if for such a metric \(h\) the Lipschitz simplicial
volume is \(v\), we can take fundamental cycles with
\(L_h(z_j)<\infty\) whose norms tend to this value. By completeness,
the distance from a fixed point is proper. By \cite[Theorem~1]{Azagra}
it admits a smooth approximation \(u_0\) satisfying
\[
 \|u_0-d_h(x_0,\cdot)\|_\infty\le1,\qquad
 \operatorname{Lip}_{d_h}(u_0)\le2 .
\]
Then \(u=u_0+1\) is nonnegative and proper, and \(H_j\le2L_h(z_j)\)
with \(g_0=h\).

To apply the lemma to arbitrary locally finite cycles, we first
replace each simplex by a Lipschitz simplex, making the same choice
on every common face.

\begin{lemma}[Replacing singular simplices]\label{lem:compatible-lip}
Let \(W\) be a compact smooth manifold, possibly with boundary.
Equip \(X=W\) with any Riemannian metric. Alternatively, take
\(X=\operatorname{int}W\) with a metric equal to \(g_Y+dt^2\) on
each end \(Y\times[0,\infty)\), where \(Y\) is a component of
\(\partial W\). Let \(\mathcal F\) be a family of singular
simplices in \(X\), closed under faces, with \(\dim\sigma\le k_0\).
There are Lipschitz simplices \(S\sigma\), \(\sigma\in\mathcal F\), such that
\[
 \dim S\sigma=\dim\sigma,\quad
 (S\sigma)d_i=S(\sigma d_i),\quad
 S\sigma=\sigma\quad\text{if \(\sigma\) is Lipschitz}.
\]
There is a prism operator \(P\) such that for every locally finite chain
\(a=\sum_{\sigma\in\mathcal F}t_\sigma\sigma\), the chains \(Sa\) and \(Pa\) are locally finite and
\[
 \partial Sa=S\partial a,\qquad \|Sa\|_1\le\|a\|_1,\qquad
 Sa-a=\partial Pa+P\partial a .
\]
\(S\) and \(P\) preserve chains in \(\partial X\), so \([Sa]=[a]\) for absolute and relative cycles.
\end{lemma}
\begin{proof}
If \(\partial X\ne\varnothing\), we may replace the metric by a
bi-Lipschitz equivalent one which is a product near \(\partial X\)
and take the double. By compactness of the core and translation invariance
along each cylindrical end, the balls of
radius at most \(\rho\) are strongly convex normal balls for some
\(\rho>0\). We take \(\rho\) so small that any such ball meeting
\(\partial X\) lies in the product collar. Since the normal coordinate
is affine along geodesics in the collar, the intersections of this
ball with \(X\) and with \(\partial X\) are convex.

Set \(\delta=\rho/(k_0+1)\). By induction on \(k=\dim\sigma\)
we shall construct \(b=S\sigma\) in such a way that
\[
 \sup_{x\in\Delta^k}d(\sigma(x),b(x))\le k\delta,\qquad
 \sigma(\Delta^k)\subset\partial X\ \Longrightarrow\ b(\Delta^k)\subset\partial X .
\]
If the given simplex is Lipschitz, we leave it fixed. In particular,
this defines the map on the vertices. Otherwise, by the induction
hypothesis, the equalities \(b d_i=S(\sigma d_i)\) already define
\(b\) on \(\partial\Delta^k\), since the definitions agree on the
intersections of the faces. Take a subdivision of \(\Delta^k\)
such that \(\operatorname{diam}\sigma(T)<\delta\) for each simplex
\(T\) of the subdivision, and put \(b=\sigma\) at the interior
vertices. We extend the map over the remaining simplices \(T\)
in order of increasing dimension. Let \(p\) be the barycenter.
Writing \([y,z]_t=\exp_y(t\log_y z)\), we put
\[
 b((1-t)p+tv)=[\sigma(p),b(v)]_t
 \qquad(v\in\partial T,\ 0\le t\le1).
\]
To see that this is well defined, let \(x\in T\). For any
\(v\in T\cap\partial\Delta^k\), we have
\[
 d(\sigma(x),b(v))
 \le d(\sigma(x),\sigma(v))+d(\sigma(v),b(v))
 <\delta+(k-1)\delta=k\delta .
\]
The ball \(B(\sigma(x),k\delta)\) contains \(\sigma(T)\), and
hence all the points from which we take the geodesic segments for
\(T\) and its faces. It follows by convexity that
\(b(T)\subset B(\sigma(x),k\delta)\). The same argument in the
boundary proves the second assertion.

It remains to verify the Lipschitz condition at the barycenter.
For each facet \(F\) of \(T\), the map
\(f=\log_{\sigma(p)}\circ b|_F\) is Lipschitz by induction on
\(\dim T\). If \(x=p+t(v-p)\), \(y=p+s(w-p)\), where
\(v,w\in F\) and \(0\le t\le s\le1\), then
\[
 \begin{aligned}
 t|v-w|&\le |x-y|+(s-t)\operatorname{diam}T,\\
 |tf(v)-sf(w)|&\le\operatorname{Lip}(f)\,t|v-w|+\|f\|_\infty(s-t).
 \end{aligned}
\]
Since \(t\) is an affine function on the cone over this facet, the
two inequalities imply that \(b(x)=\exp_{\sigma(p)}(tf(v))\) is
Lipschitz on the cone. By dividing a line segment at the faces of
the finitely many cones, we obtain the Lipschitz condition on
\(\Delta^k\).

Joining corresponding points by geodesic segments, we obtain a
homotopy \(H_\sigma(x,t)=[\sigma(x),b(x)]_t\). By construction,
\[
 H_{\sigma d_i}=H_\sigma\circ(d_i\times\id),\qquad
 \operatorname{im}\sigma\subset\partial X\ \Longrightarrow\
 \operatorname{im}H_\sigma\subset\partial X .
\]
Thus the usual prism operator satisfies \(\partial P+P\partial=S-\id\),
also for chains relative to \(\partial X\). Moreover, for any compact
subset \(K\subset X\), our choice of the radii gives
\[
 \operatorname{im}H_\sigma\cap K\ne\varnothing
 \ \Longrightarrow\
 \operatorname{im}\sigma\cap\{y:d(y,K)\le\rho\}\ne\varnothing .
\]
The closed neighborhood on the right is compact. Hence for a locally
finite chain only finitely many of the corresponding prisms and their
end faces meet the given compact set. Since each \(S\sigma\) is a
single simplex, we have
\[
 Sa=\sum_\sigma t_\sigma S\sigma,\qquad
 \partial Sa=S\partial a,\qquad
 \|Sa\|_1\le\sum_\sigma|t_\sigma|=\|a\|_1 . \qedhere
\]
\end{proof}

We shall now make the height affine on each simplex sufficiently
far out on the collar. For this purpose we first choose a coordinate
whose oscillation on the simplices of each cycle is bounded.

\begin{lemma}[Affine heights on a collar]\label{lem:collar-height}
In the setting of Proposition~\ref{pr:metric}, let \((z_j)_{j\ge1}\)
be a sequence of locally finite fundamental cycles. There are a smooth
proper \(u:N\to[0,\infty)\)
and fundamental cycles \(z'_j\) with individually Lipschitz simplices such that
\[
 \|z'_j\|_1\le\|z_j\|_1,\qquad
 \sup_{\sigma'\in\operatorname{supp}z'_j}\operatorname{Lip}(u\circ\sigma')
       <\infty\quad\text{for each }j .
\]
\end{lemma}
\begin{proof}
Take a metric which is a product on \(Y\times[0,\infty)\), where
\(Y=\partial W\). By Lemma~\ref{lem:compatible-lip} we may replace
\(z_j\) by \(Sz_j\), since \([Sz_j]=[N]\) and
\(\|Sz_j\|_1\le\|z_j\|_1\). We still denote this cycle by \(z_j\).
Extend the coordinate \(t\) by zero on the compact core and set
\(K_T=\{t\le T\}\). Starting with \(T_0=0\), we choose successively
\(T_{k+1}\ge T_k+1\) such that
\[
 \sigma\in\bigcup_{j\le k}\operatorname{supp}z_j,\quad
 \operatorname{im}\sigma\cap K_{T_k}\ne\varnothing
       \quad\Longrightarrow\quad \operatorname{im}\sigma\subset\{t<T_{k+1}\}.
\]
This is possible by local finiteness. Choose a smooth coordinate
\(r\) on the end with \(r(T_k)=k\) and \(r'>0\). To obtain \(r\),
start with the density \(e^{-t}/2\). On each interval
\([T_k,T_{k+1}]\) add a nonnegative smooth function supported in
its interior so that the integral is one. Integrating the resulting
density from zero gives the desired coordinate. We extend \(r\)
continuously by zero on the core.

If \(\min r\circ\sigma\in[k,k+1)\) and \(k\ge j\), the choice made
at step \(k+1\) implies that \(\max r\circ\sigma<k+2\). All the
other simplices of the cycle meet the compact set \(\{r\le j\}\),
so there are only finitely many of them. Hence
\[
 C_j:=\sup_{\sigma\in\operatorname{supp}z_j}
                  \operatorname{osc}(r\circ\sigma)<\infty .
\]

Let \(x=(x_i)\) be the barycentric coordinates on the simplex and set
\(a_\sigma(x)=\sum_i x_i\,r(\sigma(e_i))\). Take a smooth function
\(0\le\chi\le1\) which is zero on \([0,1]\) and one on \([2,\infty)\).
Writing \(\sigma(x)=(y,s)\) in terms of the coordinate \(r\), we put
\[
 H_v\sigma(x)=\bigl(y,s+v\chi(s)(a_\sigma(x)-s)\bigr),\quad 0\le v\le1,
 \qquad H_v\sigma(x)=\sigma(x)\quad\text{on the core}.
\]
The two definitions agree near the boundary of the core.
For \(z_j=\sum_\sigma t_{j,\sigma}\sigma\), set
\[
 z'_j=\sum_\sigma t_{j,\sigma}H_1\sigma .
\]
Since \(a_{\sigma d_i}=a_\sigma d_i\), we have
\(H_v(\sigma d_i)=(H_v\sigma)d_i\) for every face. Thus the
corresponding prisms give a chain homotopy. On each simplex of
\(z_j\) the height changes by at most \(C_j\). Hence a prism meeting
\(\{r\le R\}\) comes from a simplex meeting \(\{r\le R+C_j\}\).
It follows that the prisms are locally finite and \([z'_j]=[N]\).
Moreover, \(\|z'_j\|_1\le\|z_j\|_1\), and each \(H_1\sigma\) is
Lipschitz, since it is locally Lipschitz on a compact simplex.

Finally, let \(\psi\) be a smooth nonnegative function which is
constant near zero and satisfies \(\psi(t)=t\) for \(t\ge2\).
Then \(u=\psi\circ r\) is smooth on \(N\) and proper. If
\(\min r\circ\sigma\ge2\), the affine function also takes values
at least two, and we obtain
\[
 u\circ H_1\sigma=a_\sigma,\qquad
 \operatorname{Lip}(a_\sigma)\le c_m
 \bigl(\max_i r(\sigma(e_i))-\min_i r(\sigma(e_i))\bigr)\le c_m C_j .
\]
Here the first inequality follows by subtracting the least vertex
value and estimating the gradient on the fixed Euclidean simplex.
For each cycle only finitely many simplices meet \(\{r\le2\}\),
and on each of them the new height is Lipschitz. This proves the
lemma.
\end{proof}

\begin{proof}[Proof of Proposition~\ref{pr:metric}]
Take a sequence of locally finite fundamental cycles \(z_j\) such
that \(\|z_j\|_1\to\|N\|_{\lfv}\). Applying Lemma~\ref{lem:collar-height}
and then Lemma~\ref{lem:heightmetric}, we obtain a single metric
\(h\in\mathcal G(N)\) for which the simplices of each \(z'_j\) have
a common Lipschitz bound. It follows that
\[
 \|N\|_{\lfv}\le\|(N,d_h)\|_{\Lip}
 \le\liminf_j\|z'_j\|_1\le\lim_j\|z_j\|_1=\|N\|_{\lfv}. \qedhere
\]
\end{proof}

As an application, let us consider the moduli spaces of five and
six ordered points on the sphere. For \(n=5,6\), the compactification
\(\overline{\M}_{0,n}\) is smooth and its boundary is a divisor with
normal crossings \cite[Theorem~2.7]{Knudsen}, \cite[Fact~1, p.~551]{Keel}.
On the real oriented blow-up along this divisor, take the product
of the boundary defining functions. Near a point common to \(k\)
faces this product is of the form \(a r_1\cdots r_k\), where
\(a>0\) is smooth. Thus all sufficiently small positive values are
regular. The construction of a collar in Section~\ref{sub:five-core}
applies for any \(k\), so that \(\M_{0,n}\) is the interior of a
compact smooth manifold.

For \(n=5\), by Proposition~\ref{pr:metric} and Theorem~\ref{th:five},
we have
\[
 12\le V=\min_{h\in\mathcal G(M)}\|(M,d_h)\|_{\Lip}
              \le\|(M,d_T)\|_{\Lip}<\infty .
\]
Here we have used the fact that McMullen's metric belongs to
\(\mathcal G(M)\) and has the same uniformly Lipschitz cycles as
\(d_T\). For \(X=\M_{0,6}\), Ji's vanishing theorem for finite-index
subgroups \cite[Theorem~6.1]{Ji}, together with
Proposition~\ref{pr:metric} and \eqref{eq:genus-zero-lip}, gives
\[
 0=\|X\|_{\lfv}=\|(X,d_h)\|_{\Lip},\qquad
 \|(X,d_{\rm Mc})\|_{\Lip}=\|(X,d_T)\|_{\Lip}\ge8 ,
\]
where \(h,g_{\rm Mc}\in\mathcal G(X)\). This completes the proof of
Theorem~\ref{th:metric}.

In fact, we may prescribe McMullen's metric on any given compact
subset without changing the vanishing result. For any compact
\(K\subset X\), take a smooth function \(0\le\theta\le1\) with
compact support, equal to one in a neighborhood of \(K\). Then
\(h_K=\theta g_{\rm Mc}+(1-\theta)h\) coincides with \(g_{\rm Mc}\)
near \(K\) and is globally bi-Lipschitz equivalent to \(h\) by the
compactness of \(\operatorname{supp}\theta\). Taking a compact
exhaustion \(K_j\), we obtain
\[
 h_{K_j}\longrightarrow g_{\rm Mc}\ \text{in }C^\infty_{\rm loc},\qquad
 \|(X,d_{h_{K_j}})\|_{\Lip}=0<8\le\|(X,d_{\rm Mc})\|_{\Lip}.
\]
Thus the Lipschitz simplicial volume is not lower semicontinuous
at \(g_{\rm Mc}\) in the topology of smooth convergence on compact sets.

\subsection{The Lipschitz spectrum of open manifolds}\label{sub:spectrum}

\begin{figure}[H]
\centering
\includegraphics{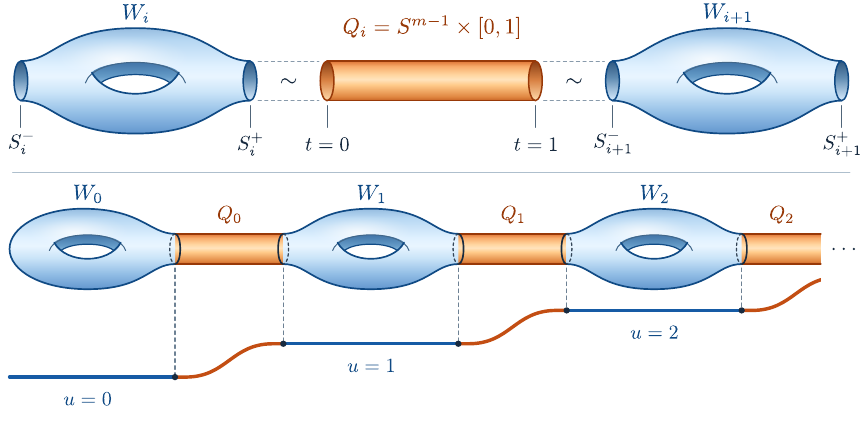}
\caption{The cylinder \(Q_i\) joins \(S_i^+\) to \(S_{i+1}^-\) (top).
The height \(u\) is constant on each blue block and rises by one
across each orange cylinder (bottom).}
\label{fig:linear-sum}
\end{figure}

We shall now apply the construction of a metric with a prescribed
height to the infinite connected sums of Heuer and L\"oh
\cite[\S2]{HL}. In order to define the height, we insert a cylinder
between each pair of successive summands (see Figure~\ref{fig:linear-sum}).

Let \(M_0,M_1,\ldots\) be closed connected oriented smooth
\(m\)-manifolds, \(m\ge4\). Choose disjoint closed coordinate balls
\(B_i^\pm\subset M_i\), omitting \(B_0^-\). We set \(S_i^\pm=\partial B_i^\pm\) and
\[
 \begin{aligned}
 W_0&=M_0\setminus\operatorname{int}B_0^+,
 &\partial W_0&=S_0^+,\\
 W_i&=M_i\setminus\bigl(\operatorname{int}B_i^-\sqcup
                    \operatorname{int}B_i^+\bigr),
 &\partial W_i&=S_i^-\sqcup S_i^+\quad(i\ge1).
 \end{aligned}
\]
We join \(S_i^+\) to \(S_{i+1}^-\) by the cylinder
\(Q_i=S^{m-1}\times[0,1]\). More precisely, let
\(\phi_i^\pm:D^m\to B_i^\pm\) be orientation-preserving
parametrizations and let \(\iota\) be a reflection of \(S^{m-1}\).
We identify
\[
  (x,0)\sim\phi_i^+(\iota x),\qquad
  (x,1)\sim\phi_{i+1}^-(x)\qquad (x\in S^{m-1}).
\]
If we orient \(Q_i\) by taking the interval factor first, both
identifications reverse the induced boundary orientations. Inserting
the cylinders amounts to lengthening a locally finite family of
disjoint collars. By reparametrizing the collars, we obtain the usual
linear connected sum \(N\) up to diffeomorphism. For this manifold
Heuer and L\"oh \cite[Claims~2.1 and~2.2, Remark~2.3]{HL} proved that
\begin{equation}\label{eq:block-volume}
 N=M_0\mathbin{\#}M_1\mathbin{\#}\cdots,\qquad
 \|N\|_{\lfv}=\sum_{i\ge0}v_i,\qquad v_i=\|M_i\|.
\end{equation}

Let \(f:[0,1]\to[0,1]\) be a smooth nondecreasing function which is
zero near \(0\) and one near \(1\). We define \(u:N\to[0,\infty)\) by
\[
  u|_{W_i}=i,\qquad u|_{Q_i}(x,t)=i+f(t).
\]
Since \(f\) is constant near the endpoints, \(u\) is smooth across
the gluing spheres. Moreover, each sublevel set is contained in a
finite union of compact blocks and cylinders. Hence \(u\) is proper.

Let us give a direct proof of the lower bound in
\eqref{eq:block-volume} which also applies when the series diverges.
Collapse \(S_k^+\) and the whole part beyond it to a point.
The collar on the other side of the sphere becomes a ball.
In this way we obtain a map
\[
 p_k:N\longrightarrow M_0\mathbin{\#}\cdots\mathbin{\#}M_k .
\]
Let \(z\) be a summable locally finite fundamental cycle of \(N\).
Although \(p_k\) is not proper, the induced map on finite chains
has norm at most one and hence extends to the \(\ell^1\)-completions.
Only finitely many simplices of \(z\) meet the compact part ending
with \(W_k\). All the others are mapped to the same constant simplex,
and the sum of their coefficients converges absolutely. It follows
that \((p_k)_*z\) is a finite cycle. For \(x\in\operatorname{int}W_0\)
we have \(p_k^{-1}(p_k(x))=\{x\}\), and \(p_k\) preserves orientation
near \(x\). So this cycle has local degree one at \(p_k(x)\) and is
a fundamental cycle. By the additivity of simplicial volume under
connected sums \cite[Theorem~1.3]{BBFIPP}, we have
\[
 \sum_{i=0}^k v_i
   =\|M_0\mathbin{\#}\cdots\mathbin{\#}M_k\|
   \le\|(p_k)_*z\|_1\le\|z\|_1 .
\]
Taking the supremum over \(k\) and then the infimum over all such
cycles, we obtain the lower bound. To prove the reverse inequality
when the series converges, we shall choose fundamental cycles for
which we can also estimate the Lipschitz constant of the height.

\begin{lemma}[Fundamental cycles on the connected sum]\label{lem:block-height}
If \(r=\sum_i v_i<\infty\), there are locally finite fundamental cycles
\(c_j\) on \(N\) with individually Lipschitz simplices such that
\[
 \|c_j\|_1\le r+2^{-j},\qquad
 \sup_{j,\ \sigma\in\operatorname{supp}c_j}\operatorname{Lip}(u\circ\sigma)
        <\infty .
\]
\end{lemma}
\begin{proof}
Fix \(\delta>0\) and set \(\epsilon_i=\delta2^{-i}\). By filling the
boundary spheres of \(W_i\) with balls we recover \(M_i\). A ball
has relative simplicial volume zero, since a map of degree two on
its boundary extends by coning to a map of the same degree on the
pair. As the boundary spheres are simply connected, we obtain
\(\|W_i,\partial W_i\|=v_i\) by additivity
\cite[Theorem~1.3]{BBFIPP}. Moreover, by \cite[Corollary~1.6]{BBFIPP}
we can choose a finite relative fundamental cycle \(a_i\) of
\((W_i,\partial W_i)\) such that \(\|a_i\|_1\le v_i+\epsilon_i\)
and \(\|\partial a_i\|_1\le\epsilon_i\). Denote by \(S_{W_i}\)
the operator on \(W_i\) given in Lemma~\ref{lem:compatible-lip}
and put \(z_i=S_{W_i} a_i\). Then
\[
 [z_i]=[W_i,\partial W_i],\qquad
 \|z_i\|_1\le v_i+\epsilon_i,\qquad
 \|\partial z_i\|_1=\|S_{W_i}\partial a_i\|_1\le\epsilon_i .
\]
The inclusions of the compact blocks and cylinders into \(N\) have
bounded derivatives for any fixed smooth background metric. Thus
the simplices of each of these cycles are Lipschitz in the connected
sum. Write \(\partial z_i=\beta_i^-+\beta_i^+\), where
\(\beta_i^\pm\) denotes the part of the boundary on \(S_i^\pm\)
and \(\beta_0^-=0\).

To join two successive cycles, we first move \(\beta_i^+\) along
\(Q_i\) to a cycle \(\widehat\beta_i^+\) on \(S_{i+1}^-\).
By our choice of orientations, \(\widehat\beta_i^+\) and
\(\beta_{i+1}^-\) represent opposite fundamental classes. Hence
\(r_i=\widehat\beta_i^++\beta_{i+1}^-\) bounds on this sphere.
We take the usual prism \(\mathsf{Cyl}_i\) over \(\beta_i^+\)
and choose a filling \(\widetilde b_i\) of \(r_i\) in \(S_{i+1}^-\)
so that
\[
 \begin{aligned}
  \partial\mathsf{Cyl}_i&=\widehat\beta_i^+-\beta_i^+,&
       \|\mathsf{Cyl}_i\|_1&\le m\,\epsilon_i,\\
  \partial\widetilde b_i&=r_i,&
       \|\widetilde b_i\|_1&\le K(\epsilon_i+\epsilon_{i+1}).
 \end{aligned}
\]
The first estimate follows from the subdivision of
\(\Delta^{m-1}\times[0,1]\) into \(m\) simplices of top dimension.
The second follows from the uniform boundary condition on
\(S^{m-1}\) \cite[proof of Claim~2.1]{HL}, with the same constant
for all the spheres. Since every simplex of \(r_i\) is Lipschitz,
the operator of Lemma~\ref{lem:compatible-lip} on \(S_{i+1}^-\)
does not change this cycle. Thus
\[
 b_i=S\widetilde b_i,\qquad
 \partial b_i=S\partial\widetilde b_i=Sr_i=r_i,\qquad
 \|b_i\|_1\le\|\widetilde b_i\|_1 .
\]

Consider the chain \(c_\delta=\sum_{i\ge0}(z_i+\mathsf{Cyl}_i-b_i)\).
It is locally finite, since every compact subset meets only finitely
many blocks and cylinders. From the above equalities we get
\[
 \partial(z_i+\mathsf{Cyl}_i-b_i)=\beta_i^- - \beta_{i+1}^- .
\]
Summing over \(i\ge0\), we obtain \(\partial c_\delta=0\), since
\(\beta_0^-=0\). At an interior point of \(W_0\) only \(z_0\)
contributes to the local class. Hence \([c_\delta]=[N]\).
By the three estimates above,
\[
 \|c_\delta\|_1\le r+\sum_{i\ge0}
   \bigl((1+m)\epsilon_i+K(\epsilon_i+\epsilon_{i+1})\bigr)
 =r+(2+2m+3K)\delta .
\]

It remains to estimate the height on the prism simplices, since it
is constant on each simplex of \(z_i\) and \(b_i\). In the product
coordinates on the cylinder, a prism simplex is of the form
\(\sigma=(\tau,\id)\circ(s_a,t_a)\), where
\((s_a,t_a):\Delta^m\to\Delta^{m-1}\times[0,1]\) is one of the \(m\)
affine maps in the fixed subdivision of the prism. Thus
\[
 u\circ\sigma=i+f\circ t_a,\qquad
 \operatorname{Lip}(u\circ\sigma)
 \le \operatorname{Lip}(f)\max_{1\le a\le m}\operatorname{Lip}(t_a).
\]
This estimate is independent of the block and of \(\delta\).
Taking \(c_j=c_{\delta_j}\) with \(\delta_j=2^{-j}/(2+2m+3K)\),
we obtain the required sequence.
\end{proof}

\begin{proof}[Proof of Theorem~\ref{th:spectrum}]
For \(m\ge4\), the simplicial volumes of closed connected oriented
smooth manifolds of this dimension form a dense subset of
\([0,\infty)\) \cite[Theorem~A]{HLclosed}, \cite[Remark~2.3]{HL}.
Suppose first that \(0<r<\infty\). Set \(R_0=r\). By the density
just mentioned, we may choose \(M_i\) successively so that
\(R_i/2<v_i<3R_i/4\) and put \(R_{i+1}=R_i-v_i\). At each step
the remainder is less than half the preceding one. Hence
\(R_i\to0\) and \(\sum_i v_i=r\). For \(r=0\) we simply take
\(M_i=S^m\) for all the summands.

In either case, applying Lemma~\ref{lem:heightmetric} to the cycles
obtained in Lemma~\ref{lem:block-height}, we get a complete metric
of finite volume for which each of these cycles has a finite
Lipschitz bound. By \eqref{eq:block-volume}, we have
\[
 r=\|N\|_{\lfv}\le\|(N,d_h)\|_{\Lip}
                  \le\liminf_j\|c_j\|_1\le r .
\]
For \(r=\infty\), take each \(M_i\) to be the same closed manifold
of positive simplicial volume. It follows from \eqref{eq:block-volume}
that \(\|N\|_{\lfv}=\infty\). Applying Lemma~\ref{lem:heightmetric}
with the same function \(u\) and \(J=\varnothing\), we obtain
\(h\in\mathcal G(N)\). Then \(\|(N,d_h)\|_{\Lip}\ge\|N\|_{\lfv}=\infty\).
\end{proof}

For fixed \(m\ge2\), first take the minimum over \(\mathcal G(N)\)
and then let \(N\) run through the interiors of compact connected
oriented smooth \(m\)-manifolds with nonempty boundary. The set of
minima is countable by Proposition~\ref{pr:metric} and
\cite[Theorem~B]{HL}. Indeed, in the remaining case
\(\|N\|_{\lfv}=\infty\), the Lipschitz simplicial volume is infinite
for every metric, and Lemma~\ref{lem:heightmetric} applied with
\(J=\varnothing\) and a smooth proper exhaustion gives
\(\mathcal G(N)\ne\varnothing\).

If we consider all the values instead of the minima, we are led to
the following special case of the question concerning Theorem~B in
\cite[Question~1.4]{HL}. For these interiors \(N\), is the set
of values \(\|(N,d_h)\|_{\Lip}\) countable when both \(N\) and
\(h\in\mathcal G(N)\) vary?

\section{Circle classes and the boundary of the five-point space}\label{sec:boundary}

Fix a marked point \(i\). We shall choose a representative of \(u_i\) whose
restriction to each boundary piece is given by the cyclic order on a circle or
is zero. Its ordinary primitive on a compact core will give the finite term.
On the end we shall use bounded cochains.

\subsection{The Nielsen action}\label{sub:circles}
Set \(I=\{1,\ldots,5\}\). The contractible Teichm\"uller cover gives
\(\pi_1 M=\operatorname{PMod}_{0,5}\). We read products of loops from left to
right and let deck transformations act on the left. Thus a motion of the
punctures corresponds to the inverse of its terminal homeomorphism. In fact,
for two successive motions with terminal maps \(g\) and \(h\) the product
corresponds to \((hg)^{-1}=g^{-1}h^{-1}\).

Let \((\Sigma_i,o_i)\) be the four-punctured sphere obtained by filling in the
puncture \(i\) and taking it as the base point. Choose a complete hyperbolic
metric of finite area and a lift \(\widetilde o_i\in\HH^2\) of the marked
point. Each pure mapping class is represented by a diffeomorphism \(g\) fixing
\(o_i\) and equal to the identity near the cusps. Its based lift
\(\widetilde g\) is bi-Lipschitz. For any deck transformation \(a\) of
\(\HH^2\to\Sigma_i\) we have
\[
 \widetilde g(\widetilde o_i)=\widetilde o_i,\qquad
 \widetilde g a\widetilde g^{-1}=g_*(a).
\]
Thus \(\partial_\infty\widetilde g\) carries the attracting fixed point of
each hyperbolic element \(a\) to that of \(g_*(a)\). Since these points are
dense in the ideal circle, the boundary map depends only on the based isotopy
class. It also carries the unique fixed point of a parabolic element to that
of its image. As based lifts compose, we obtain the Nielsen action
\[
 \rho_i:\pi_1M\longrightarrow\operatorname{Homeo}^+(S_i^1),\qquad
 [g]\longmapsto\partial_\infty\widetilde g,\qquad
 S_i^1=\partial_\infty\HH^2.
\]
For the closed surface case see \cite[\S\S5.5 and~8.2]{FM}.
Here \(\Sigma_i\) has finite area and hence is Nielsen-convex.
For the boundary extension, equivariance and isotopy invariance see
\cite[Proposition~6]{Tappu}, and for the argument with attracting fixed
points see \cite[Appendix~A.2]{Nielsen}. If we change the marked
metric, the two actions are conjugate by an orientation-preserving
homeomorphism of the ideal circle. In fact, one can choose a diffeomorphism in
the marking class which is isometric near the cusps and bi-Lipschitz on the
compact part.

Since the deck group acts freely, we can define a \(\rho_i\)-equivariant map
\(\zeta:\widetilde M\to S_i^1\) by choosing one value on each orbit. The
normalized orientation function \(\gamma=\Or/2\) is an alternating
\(2\)-cocycle, as is seen by omitting in turn the four points of a cyclically
ordered quadruple. For the action \(\rho_i\) set
\begin{equation}\label{eq:nielsen}
 c_i(\sigma)=\gamma\bigl(\zeta\widetilde\sigma(e_0),
        \zeta\widetilde\sigma(e_1),\zeta\widetilde\sigma(e_2)\bigr),
 \qquad u_i=[c_i]\in H_b^2(M;\R).
\end{equation}
Here we may take any lift of the simplex, by equivariance. As we use only the
values at the vertices, \(\zeta\) need not be continuous.

To compare two choices we use a prism. For a bounded alternating \(2\)-cocycle
\(b\) on triples and two vertex maps \(f,g\) to its domain set
\begin{equation}\label{eq:change-vertices}
 \begin{aligned}
 P_{f,g}(s,t)&=b(fs,gs,gt)-b(fs,ft,gt),\\
 \delta P_{f,g}&=g^*b-f^*b,\qquad
 \|P_{f,g}\|_\infty\le2\|b\|_\infty .
 \end{aligned}
\end{equation}
In fact, applying \(\delta b=0\) to the three tetrahedra of the prism joining
the two triples gives the second equality. If \(b\) is invariant and \(f,g\)
are equivariant, the cochain so obtained is invariant. In particular, the
class \(u_i\) is independent of the choice of \(\zeta\).

\subsection{A compact core and its intersection matrix}\label{sub:five-core}
For \(k\in I\), let
\[
 f_k:M\longrightarrow P,\qquad
 [p_1,\ldots,p_5]\longmapsto[p_1,\ldots,\widehat p_k,\ldots,p_5]
\]
be the map forgetting the \(k\)-th point. Fix \(j\ne i\) and denote the other
three labels by \(b_0,b_1,b_\infty\). Let \(\varphi\) be the unique M\"obius
transformation with \(\varphi(p_{b_s})=s\) for \(s=0,1,\infty\). Using these
three labels to identify both targets with \(P\), we obtain
\begin{equation}\label{eq:openprod}
 (f_i,f_j):M\xrightarrow{\ \cong\ }(P\times P)\setminus\Delta,\qquad
 (x,y)=(\varphi(p_j),\varphi(p_i)),\qquad \Delta=\{x=y\}.
\end{equation}
For example, after fixing the points with labels \(1,2,3\) at zero, one and
infinity, the map \((f_4,f_5)\) takes \([0,1,\infty,p_4,p_5]\) to
\((p_5,p_4)\). Permuting the four labels of either target induces a
holomorphic isometry of \(P\).

With the coordinates in \eqref{eq:openprod}, set \(S_0=\{0,1,\infty\}\) and
\[
 X=\operatorname{Bl}_{\{(s,s):s\in S_0\}}\bigl(\CP^1\times\CP^1\bigr),
 \qquad D=X\setminus M .
\]
This gives the usual model of \(\overline{\M}_{0,5}\). In fact, over the first
factor the blow-ups separate the four sections \(y=0,1,\infty,x\) at their
three points of intersection, giving the universal stable four-pointed curve
\cite[Corollary~2.6]{Knudsen}, \cite[pp.~547--549]{Keel}.

Denote by \(X_s,Z_s,D_0\) the strict transforms of \(x=s,\ y=s,\ x=y\),
respectively, and by \(E_s\) the exceptional curve over \((s,s)\). Then the
reduced divisor
\begin{equation}\label{eq:five-divisor}
 D=D_0\ \cup\!\bigcup_{s\in S_0}(X_s\cup Z_s\cup E_s)
\end{equation}
has simple normal crossings. We index its components by the two-element
subsets \(C\subset I\). For any \(C\) denote by \(D_C\) the component whose
general point represents a nodal curve with these two marks on the
three-pointed tail, the node being the third point. In the above coordinates
we have
\[
 \begin{array}{c|cccc}
 D_C & X_s & Z_s & D_0 & E_s\\ \hline
 C & \{j,b_s\} & \{i,b_s\} & \{i,j\}
       & \{b_t:t\in S_0,\ t\ne s\}.
 \end{array}
\]
For instance, on \(E_s\) the marks \(i,j,b_s\) come together, leaving the
other two on the rigid component. Each ruling in the table passes through one
center, so its strict transform has self-intersection \(0-1\). For the
diagonal we obtain \(2-3\), and each exceptional curve has square \(-1\). The
three curves through a center have distinct tangents, so their strict
transforms meet the exceptional curve in three distinct points. The only other
intersections are \(X_s\cap Z_t\) for \(s\ne t\). Hence
\begin{equation}\label{eq:intersection}
 B_{CC'}=D_C\cdot D_{C'}=
 \begin{cases}
 -1 & C=C',\\
  1 & C\cap C'=\varnothing,\\
  0 & \text{otherwise}.
 \end{cases}
\end{equation}
We write \(C'\sim C\) if \(D_C\) and \(D_{C'}\) meet transversely.

Consider the \emph{real oriented blow-up} \(\widehat X\to X\) along \(D\). For
each local coordinate defining a branch of the divisor, we retain the argument
even at radius zero. At a double point the map is given by
\[
 (r_1,\theta_1,r_2,\theta_2)\longmapsto
 (z_1,z_2)=(r_1e^{i\theta_1},r_2e^{i\theta_2}),\qquad r_1,r_2\ge0 .
\]
The fiber over a double point is therefore \(S^1\times S^1\), and
\(\operatorname{int}\widehat X=M\).

\begin{figure}[htbp]
\centering
\includegraphics{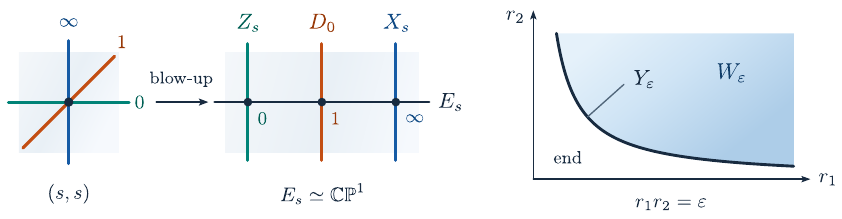}
\caption{The strict transforms \(Z_s,D_0,X_s\) meet \(E_s\) at
\(0,1,\infty\), respectively (left). In a radial slice at a double
point (right), \(Y_\varepsilon\) is the hyperbola \(r_1r_2=\varepsilon\)
and \(W_\varepsilon\) is the shaded region \(r_1r_2\ge\varepsilon\).}
\label{fig:five-corner}
\end{figure}

Let \(\rho_C\ge0\) be a smooth defining function for the face over \(D_C\),
vanishing to first order along this face and positive elsewhere. Set
\begin{equation}\label{eq:five-core}
 R=\prod_{C}\rho_C,\qquad
 W=W_\varepsilon=\{R\ge\varepsilon\},\qquad
 Y=Y_\varepsilon=\{R=\varepsilon\}=\partial W_\varepsilon .
\end{equation}
For \(\varepsilon>0\) sufficiently small, \(W_\varepsilon\) is a compact
smooth four-manifold with boundary \(Y_\varepsilon\). In fact, near a point
common to \(k\) faces (\(k=1,2\)), we can write \(R=a\,r_1\cdots r_k\) with
\(a>0\) smooth. It follows that
\(\partial_{r_1}\log R=1/r_1+\partial_{r_1}\log a>0\) for \(r_1>0\)
sufficiently small. By the compactness of the boundary all levels in some
interval \(0<R<\varepsilon_0\) are regular. At a corner, by including the
factor \(a\) in one of the radial coordinates we see that the arc
\(r_1r_2=\varepsilon\) replaces the two coordinate axes (see
Figure~\ref{fig:five-corner}).

On \(0<R\le\varepsilon\) choose a smooth metric and set
\(\mathcal V=-R\nabla R/|\nabla R|^2\). Since \(dR(\mathcal V)=-R\), the flow
\(\Phi_t\) satisfies \(R(\Phi_t(y))=\varepsilon e^{-t}\) for \(y\in Y\). It
exists between any two positive levels by compactness of the region between
them. Taking the flow time \(t\) as coordinate gives the diffeomorphism
\begin{equation}\label{eq:five-end}
 Y\times[0,\infty)\xrightarrow{\ \cong\ }\{0<R\le\varepsilon\},\quad
 (y,t)\longmapsto\Phi_t(y),\qquad t=\log(\varepsilon/R).
\end{equation}
Hence \(M=W\cup_Y(Y\times[0,\infty))\). By stretching a collar inside the
boundary we obtain \(M\cong\operatorname{int}W\).

\subsection{The pieces of the boundary}\label{sub:cusp-graph}
The ten components and fifteen double points of \eqref{eq:five-divisor} give
the vertices and edges of its incidence graph. Each \(D_C\cong\CP^1\) meets
three others. Removing an open disk about each intersection gives a compact
pair of pants \(Q_C\).

\begin{figure}[htbp]
\centering
\includegraphics{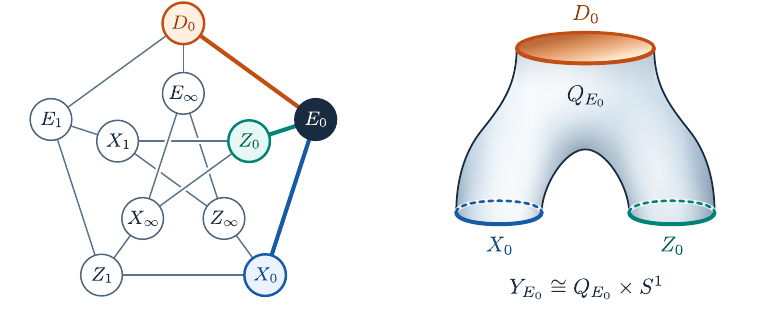}
\caption{The incidence graph of \(D\) (left) and the pair of pants
\(Q_{E_0}\) (right). Each edge represents one intersection and one
gluing torus. The three bold edges at \(E_0\) and the corresponding
cuffs are colored as in Figure~\ref{fig:five-corner} for \(s=0\).
Dashed arcs show the hidden halves of the lower cuffs.
The product of each cuff with the normal circle is a gluing torus
of \(Y_{E_0}\).}
\label{fig:five-incidence}
\end{figure}

Over \(Q_C\) we identify a tubular neighborhood of \(D_C\) with its normal
disk bundle, using the local complex coordinates of the two branches near each
crossing. Let \(z=re^{i\theta}\) be the normal coordinate in a local frame and
\(w\) a coordinate on the base. Since \(R=A(r,\theta,w)r\) with \(A>0\) and
\(\partial_r R>0\) near \(r=0\), the equation \(R=\varepsilon\) determines
\(r=r_\varepsilon(\theta,w)\). By radial isotopy the positive fiber over
\(w_*\) is identified with the \emph{meridian}
\[
 \mu_C(\theta)=(\tau e^{i\theta},w_*),\qquad 0\le\theta\le2\pi,
 \quad \tau>0\ \text{small}.
\]
This circle bundle is trivial since \(H^2(Q_C;\Z)=0\). At each crossing we cut
the rounded corner \(T^2\times[0,1]\) along a middle torus \(T_{CC'}\) and add
half to each adjacent piece. By stretching a collar of each cuff of \(Q_C\)
with both angles fixed, we identify the resulting piece \(Y_C\) with the
normal circle bundle over \(Q_C\) up to the boundary. Thus
\[
 Y_C\cong Q_C\times S^1,\qquad
 T_{CC'}\cong S^1_{\arg z_1}\times S^1_{\arg z_2}
       \quad (C'\sim C).
\]
The three edges incident to \(E_0\) in Figure~\ref{fig:five-incidence}
correspond to the three boundary circles of \(Q_{E_0}\).

For the analogous decomposition in the case of line arrangements see
\cite[\S\S2.4--2.5]{CS}. In a trivialization of \(Y_C\) let \(c\) be a loop
around a cuff. Since the cuff is essential in the pair of pants, the inclusion
of each gluing torus induces
\[
 \pi_1(T_{CC'})\cong\langle\mu_C,c\rangle\cong\Z^2
 \lhook\joinrel\longrightarrow
 \langle\mu_C\rangle\times\pi_1(Q_C)\cong\Z\times F_2 .
\]
By van Kampen's theorem, \(\Gamma_Y=\pi_1Y\) is the fundamental group of this
graph of groups. The vertices of its Bass--Serre tree \(T\) correspond to the
lifts of the pieces to \(\widetilde Y\), and the edges to the lifts of the
gluing tori. Thus \(\Gamma_Y\backslash T\) is the incidence graph in
Figure~\ref{fig:five-incidence}.

Denote by \(S\) the set of edge midpoints of \(T\). For a vertex \(v\) over
\(C=C(v)\) let \(S_v\) be the midpoints of the incident edges. We call \(S_v\)
the star of \(v\).

Let \(D_C^\circ\) be the complement in \(D_C\) of its three double points.
Give it the complete hyperbolic metric of curvature \(-1\) and truncate its
cusps to obtain \(Q_C\). The lifted piece over \(v\) is
\(\R\times\widetilde Q_C\). Its boundary planes give the bijections
\[
 S_v\ \longleftrightarrow\
 \{\text{boundary lines of }\widetilde Q_C\}\
 \longleftrightarrow\
 \{\text{lifted cusps of }D_C^\circ\}.
\]
By assigning to a lifted cusp its ideal point we get an injection
\(\kappa_v:S_v\hookrightarrow\partial_\infty\HH^2\). Set
\(\gamma_v=\kappa_v^*\gamma\). We use the same hyperbolic structure for all
lifts of a given piece. Thus elements of \(\Gamma_Y\) identify the
corresponding ideal circles by orientation-preserving isometries of the disks.

We define a map \(\eta:\widetilde Y\to S\) by taking on each lifted piece the
composition
\[
 \R\times\widetilde Q_C\xrightarrow{\ \mathrm{pr}_2\ }
     \widetilde Q_C\xrightarrow{\ \eta_v\ } S_v,\qquad
 \eta_v|_{\ell}=s_\ell
\]
for each boundary line \(\ell\) with label \(s_\ell\). We extend \(\eta_v\)
equivariantly to the interior by taking one value on each free
\(\pi_1Q_C\)-orbit. Since the fiber group fixes \(S_v\) pointwise, it suffices
to make the choice for one vertex in each orbit and translate. The maps agree
on common planes and are constant on the lifted fibers.

\subsection{Restrictions to a star}\label{sub:stars}
Let \(\Gamma_Y\) act on \(S_i^1\) by means of \(Y\hookrightarrow M\) and
\(\rho_i\). For \(C=C(v)\) the circle bundle gives
\begin{equation}\label{eq:weights}
 1\longrightarrow\langle\mu_C\rangle\longrightarrow
 \Gamma_v=\pi_1Y_C\xrightarrow{\ q_v\ }\pi_1D_C^\circ
 \longrightarrow1,\qquad t_C=\mathbf1_{\{i\notin C\}} .
\end{equation}
Here \(\Gamma_v\) is the stabilizer of \(v\), identified by a choice of base
path. Its action on \(S_v\) factors through \(q_v\).

\begin{lemma}\label{lem:star-maps}
There are maps \(\xi_v:S_v\to S_i^1\) such that
\[
 \xi_{gv}(gs)=\rho_i(g)\xi_v(s),\qquad
 \xi_v^*\gamma=t_{C(v)}\gamma_v
 \quad(g\in\Gamma_Y,\ s\in S_v).
\]
For \(i\in C(v)\) the map is constant. Otherwise it is a
cyclic-order-preserving injection.
\end{lemma}
\begin{proof}
Fix a vertex \(v\) in each orbit. We first construct a
\(\Gamma_v\)-equivariant map. Let \(C=\{a,b\}\) and
\(I\setminus C=\{j,k,l\}\), taking \(l=i\) if \(i\notin C\). Fix
\(p_j,p_k,p_b\) at \(0,1,\infty\), respectively, and retract the half-collars
of \(Y_C\) onto the part over \(Q_C\). As the normal radius tends to zero,
\(p_a\) tends to \(\infty\) and \(p_l\) stays in a compact subset of \(P\).
Since \(Q_C\) is compact and misses the crossings, for all small
\(\varepsilon\) we can choose a circle \(|z|=R_0\) of radius greater than one
with \(|p_l|<R_0<|p_a|\) throughout this part. We call it the seam. By isotopy
extension on each side, any loop based here can be realized by a motion fixing
the seam pointwise.

Suppose first that \(i\in C\). After filling in \(i\) the tail is a
once-punctured disk containing \(o_i\). In this case write \(k\) for its
positive peripheral generator based at \(o_i\). Since every \(g\in\Gamma_v\)
preserves this disk up to based isotopy and preserves its orientation, we have
\[
 g_*(k)=k,\qquad
 \rho_i(g)\operatorname{Fix}_\infty(k)=\operatorname{Fix}_\infty(k).
\]
The parabolic element \(k\) has a unique fixed point on the ideal circle. We
take \(\xi_v\) to be constant at this point.

Suppose next that \(i\notin C\). The map \(f_a\) extends to
\(\bar f_a:X\to\overline{\M}_{0,4}\) by forgetting \(a\) and contracting any
component which becomes unstable \cite[Proposition~2.1]{Knudsen}. On \(D_C\)
the rigid tail is contracted, so \(b\) takes the place of the node
\cite[Fact~2, pp.~551--552]{Keel}. Normalizing \(j,k,*\) to \(0,1,\infty\),
with the asterisk denoting the node, we obtain
\[
 \phi_C=\bar f_a|_{D_C^\circ}:D_C^\circ\xrightarrow{\ \cong\ }P,
 \qquad [p_i,0,1,\infty]\longmapsto p_i .
\]
Let \(\iota_C:Y_C\hookrightarrow M\) be the inclusion and
\(\mathrm{pr}_C:Y_C\to D_C^\circ\) the bundle projection followed by
\(Q_C\hookrightarrow D_C^\circ\). Retracting the half-collars changes this
projection by a homotopy along the cuffs. We then shrink the normal circles
over \(Q_C\) to their centers. Since \(Q_C\) is compact and
\(\bar f_a(Q_C)\subset P\), the image under \(\bar f_a\) stays in \(P\) for
all small \(\varepsilon\). Using the path traced by the base point during this
homotopy, we get
\[
 f_a\iota_C\simeq\phi_C\mathrm{pr}_C\quad\text{in }P,\qquad
 (f_a)_*(\iota_C)_*=(\phi_C)_*q_v .
\]

Let \(F\subset\Sigma_i\) be the side of the seam containing \(o_i\). By
filling in \(a\) we obtain on the other side a disk punctured at \(b\), thus
adding an open collar to \(F\). With \(j,k,b\) fixed at \(0,1,\infty\) we
identify \(F^+=\Sigma_i\cup\{a\}\) with \(P\). Hence the composition
\(\nu\jmath\) below is an isomorphism.
\[
 G:=\pi_1(F,o_i)\xrightarrow{\ \jmath\ }\pi_1(\Sigma_i,o_i)
        \xrightarrow{\ \nu\ }\pi_1(F^+,o_i) .
\]
On the four-point space only the mark \(i\) moves in these coordinates. For
each \(g\in\Gamma_v\) the path of this mark determines an element \(h\in G\)
by
\[
 \nu\jmath(h)=(f_a)_*(\iota_C)_*(g)=(\phi_C)_*q_v(g).
\]

Identify \(\pi_1(F^+,o_i)\) with \(G\) by \(\nu\jmath\) and let \(\Psi\) be
the terminal map of the point push along \(h\) \cite[\S4.2]{FM}. Applying the
isotopy to a based loop \(\beta\), we get
\[
 h\Psi_*(\beta)h^{-1}=\beta,\qquad
 (\Psi^{-1})_*(\beta)=h\beta h^{-1}.
\]
By the convention in Section~\ref{sub:circles} we take the inverse terminal
map. Hence \(\nu g_*=(\Psi^{-1})_*\nu\). Since \(g_*\) preserves \(\jmath G\)
and \(\nu\) is injective there, we have
\begin{equation}\label{eq:peripheral-action}
          g_*\jmath(\beta)=\jmath(h\beta h^{-1})\qquad(\beta\in G).
\end{equation}

The biholomorphism \(\phi_C:D_C^\circ\to F^+\) is an isometry for the
complete hyperbolic metrics. Lift \(\phi_C\) to the universal covers using
the same base path as for \((\phi_C)_*q_v\). This lift identifies \(S_v\)
with the lifted cusps of \(F^+\), and its boundary map identifies
\(\kappa_v(s)\) with the ideal point of the corresponding cusp. Denote by \(a_s\in G\) the positive generator of the
stabilizer of the cusp \(s\). For a nontrivial deck transformation \(u\) of
\(\HH^2\to\Sigma_i\) put \(u^+=\lim_{n\to\infty}u^n\widetilde o_i\). We define
\(\xi_v(s)=\jmath(a_s)^+\). As \(g\) acts on these cusps by the deck
transformation \(h\), it follows from \eqref{eq:peripheral-action} that
\[
 a_{gs}=ha_sh^{-1},\qquad
 \xi_v(gs)=\jmath(ha_sh^{-1})^+
          =\bigl(g_*\jmath(a_s)\bigr)^+=\rho_i(g)\xi_v(s).
\]

To check the cyclic order, choose for this vertex a marked metric in which the
seam is geodesic. The conjugacy in Section~\ref{sub:circles} takes the fixed
points back to the original circle preserving their order. In the convex lift
of \(F\) through \(\widetilde o_i\) our map is given by
\[
 \begin{array}{c|c}
 \text{peripheral lift in }F & \xi_v(s)\\ \hline
 \text{cusp} & \text{its parabolic fixed point}\\
 \text{boundary geodesic} & \text{the attracting endpoint of }\jmath(a_s).
 \end{array}
\]
The exterior intervals of the boundary geodesics are disjoint. A collar of the
seam prevents two distinct lifts from sharing an endpoint. Moreover, no
hyperbolic fixed point is parabolic. Hence the chosen points are distinct.

Let \(\widetilde\varphi:\widetilde F_{\mathrm{tr}}\to\widetilde{F^+}_{\mathrm{tr}}\) be the based lift of the
orientation-preserving collar identification after truncation.
For distinct \(s_1,s_2,s_3\in S_v\), choose an embedded tripod meeting
the boundary only at its tips on the corresponding lines \(L_{s_r}\),
\[
 \alpha_r(0)=x,\qquad \alpha_r(1)\in L_{s_r},\qquad
 \alpha_r([0,1])\cap\alpha_{r'}([0,1])=\{x\}\quad(r\ne r').
\]
Extend \(\alpha_r\) to \(\xi_v(s_r)\) along the lifted seam or through the
excised horoball, and \(\widetilde\varphi\alpha_r\) to \(\kappa_v(s_r)\) through the
corresponding horoball. The added rays are disjoint. By the Jordan curve theorem,
the cyclic order at each center agrees with that at infinity. Thus, for \(\mathbf s=(s_1,s_2,s_3)\),
\[
 \begin{aligned}
  (\xi_v^*\Or)(\mathbf s)
   &=\operatorname{ord}_x(\alpha_1,\alpha_2,\alpha_3)\\
   &=\operatorname{ord}_{\widetilde\varphi(x)}(\widetilde\varphi\alpha_1,\widetilde\varphi\alpha_2,\widetilde\varphi\alpha_3)
     =(\kappa_v^*\Or)(\mathbf s).
 \end{aligned}
\]
Hence \(\xi_v^*\gamma=\kappa_v^*\gamma=\gamma_v\).
Stabilizer equivariance makes \(\xi_{gv}(gs)=\rho_i(g)\xi_v(s)\)
well defined on all translates.
\end{proof}

\subsection{Compatible representatives}\label{sub:compatible}
For cochains on ordered tuples we denote by \(\delta\) the alternating sum
obtained by omitting one entry at a time. For singular cochains we take
\(\delta b(c)=b(\partial c)\). In both cases the cup product is defined by
using the front and back faces with one vertex in common
\cite[\S3.2]{Hatcher},
\[
 (a\smile b)(s_0,\ldots,s_{k+l})
     =a(s_0,\ldots,s_k)b(s_k,\ldots,s_{k+l}).
\]
For any cochain \(u\) of degree \(k\) on ordered tuples, we define its
alternation by
\[
 (\Alt u)(s_0,\ldots,s_k)=\frac1{(k+1)!}
 \sum_{\tau\in\mathfrak S_{k+1}}\sgn(\tau)u(s_{\tau(0)},\ldots,s_{\tau(k)}).
\]
This operator commutes with \(\delta\) and has norm at most one.

On singular chains let \(\Alt_*\) denote the signed average over affine
reorderings of the vertices. Its dual is alternation on cochains. For a chain
homotopy from \(\Alt_*\) to the identity, bounded in each degree, set
\(H^{\rm alt}_0=0\). For \(k\ge1\) denote by \(\iota_k\) the identity simplex
of \(\Delta^k\). By induction
\((\id-\Alt_*)\iota_k-H^{\rm alt}_{k-1}\partial\iota_k\) is a cycle in
\(\Delta^k\). Mapping the cone on this cycle by \(\sigma\), we obtain
\(H^{\rm alt}_k\sigma\). Then
\[
 \partial H^{\rm alt}_k+H^{\rm alt}_{k-1}\partial=\id-\Alt_*,
 \qquad \|H^{\rm alt}_k\|\le2+(k+1)\|H^{\rm alt}_{k-1}\|.
\]
Hence a bounded cocycle and its alternation represent the same bounded
cohomology class.

For any \(a\in\ell^\infty(S^{k+1})^{\Gamma_Y}\) we define a singular cochain
on the boundary by
\[
 (E_\eta a)(\sigma)=a\bigl(\eta\widetilde\sigma(e_0),\ldots,
                                    \eta\widetilde\sigma(e_k)\bigr),
                 \qquad \sigma:\Delta^k\to Y .
\]
By equivariance this value is independent of the lift. The map \(E_\eta\) has
norm at most one. Since evaluation commutes with taking faces and permuting
vertices, it commutes with \(\delta\) and alternation and preserves cup
products.

\begin{lemma}\label{lem:compatible}
There are bounded alternating \(2\)-cocycles \(\alpha\) on \(W\)
and \(a\) on \(S\), with \([\alpha]=u_i|_W\) and \(a\) invariant
under \(\Gamma_Y\), such that
\begin{equation}\label{eq:compatible}
 \alpha|_Y=E_\eta a,\qquad
 a|_{S_v^3}=t_{C(v)}\gamma_v\quad\text{for every }v .
\end{equation}
\end{lemma}
\begin{proof}
Orient the edges of the quotient graph and lift the orientations to \(T\). Let
\(v_-(s)\) be the initial vertex of the edge with midpoint \(s\) and set
\(\xi(s)=\xi_{v_-(s)}(s)\). By Lemma~\ref{lem:star-maps}, \(\xi\) is
equivariant. On \(S_v\), by \eqref{eq:change-vertices} with \(b=\gamma\) we
have
\[
 k_v=\Alt P_{\xi|_{S_v},\xi_v},\qquad
 \delta k_v=t_{C(v)}\gamma_v-(\xi|_{S_v})^*\gamma,\qquad
 \|k_v\|_\infty\le1 .
\]
Since two distinct midpoints belong to at most one common star, the cochains
\[
 k(s,t)=
 \begin{cases}
  k_v(s,t)&s,t\in S_v,\ s\ne t,\\
  0&\text{otherwise}
 \end{cases}
 \qquad\text{and}\qquad a=\xi^*\gamma+\delta k
\]
are well defined and invariant. In particular, \(a\) has the prescribed
restriction to each star.

Let \(\alpha_0=c_i|_W\). Lifting \(Y\hookrightarrow W\) to the universal
covers, we pull the vertex map of \(\alpha_0\) back to \(\widetilde Y\) and
denote it by \(f\). Equivariance uses only the induced homomorphism
\(\pi_1Y\to\pi_1W\). By evaluating \eqref{eq:change-vertices} on lifted edges
we obtain on \(Y\)
\[
 k_Y=\Alt P_{f,\xi\eta}+E_\eta k,\qquad
 \delta k_Y=E_\eta a-\alpha_0|_Y .
\]
Extending \(k_Y\) by zero on edges not contained in \(Y\), we obtain a bounded
alternating cochain \(\widehat k_Y\). Thus
\(\alpha=\alpha_0+\delta\widehat k_Y\) satisfies \eqref{eq:compatible}.
\end{proof}

\subsection{A prescribed boundary cycle}\label{sub:prescribed}
Denote by \(C_*^{\ell^1}(Z)\) the \(\ell^1\)-completion of the space of finite
real singular chains on \(Z\). This space contains all summable locally finite
chains. On the compact space \(Y\) a locally finite chain is finite, but a
chain in the completion may have infinitely many terms.

Let \(\iota:Y\hookrightarrow W\) be the inclusion and \(r:M\to W\) the
retraction obtained by collapsing the collar in \eqref{eq:five-end}. The map
induced by this retraction on the completed chains has norm at most one.

\begin{lemma}\label{lem:prescribed}
There is a finite fundamental cycle \(y\) of \(Y\) with the following
property. The four midpoint labels of each lifted tetrahedron of
\(y\) lie in one star and at least two coincide.
For every summable locally finite fundamental cycle \(z\) of \(M\)
there are a finite relative fundamental chain \(c\) of \((W,Y)\)
and a chain \(w\in C_4^{\ell^1}(Y)\) such that
\begin{equation}\label{eq:chainsplit}
 r_*z=c+\iota_*w,\qquad \partial c=\iota_*y,\qquad \partial w=-y .
\end{equation}
\end{lemma}
\begin{proof}
The three ideal arcs joining the cusps of \(D_C^\circ\) in pairs cut \(Q_C\)
into two hexagons. In each hexagon draw the diagonals from the initial vertex
of a positively oriented truncation edge. We order the vertices consistently
on shared edges and give each triangle its orientation sign. Denote the
relative fundamental chain by \(q_C\).

For any singular triangle \(\tau\) in \(Q_C\), take a lift to
\(\widetilde Q_C\) in the piece corresponding to \(v\) and set
\[
 \bar\gamma_C(\tau)=\gamma_v\bigl(\eta_v\widetilde\tau(e_0),
             \eta_v\widetilde\tau(e_1),\eta_v\widetilde\tau(e_2)\bigr).
\]
By equivariance this value is independent of both choices. Numbering the
vertices of a lifted hexagon in positive order from the chosen vertex, we
obtain
\[
 \begin{array}{c|cccccc}
  \text{vertex}&0&1&2&3&4&5\\ \hline
  \text{label}&a&a&b&b&c&c
 \end{array}
 \qquad
 \begin{array}{c|cccc}
  \text{triangle}&012&023&034&045\\ \hline
  \bar\gamma_C&0&0&1/2&0
 \end{array}
\]
since \(a,b,c\) are in positive cyclic order. If we permute the vertices of a
triangle, its coefficient and the value of the cocycle change by the same
sign. Thus the two hexagons give
\begin{equation}\label{eq:pants}
 \pair{\bar\gamma_C}{q_C}=\tfrac12+\tfrac12=1 .
\end{equation}

Let \(l\) be a single edge going once around the positive normal circle. Since
the outward normal to \(W\) points toward the deleted divisor, the boundary
has the negative product orientation. Using a section to identify \(Y_C\) with
\(S^1\times Q_C\), we set
\[
 y_C=-l\times q_C,\qquad \partial y_C=l\times\partial q_C .
\]
In the shuffle decomposition \cite[\S3.B]{Hatcher} each tetrahedron has one
vertical edge. Its endpoints have the same label in \(S_v\), since on the
lifted piece \(\eta\) factors through \(\widetilde Q_C\).

On each torus \(T=T_{CC'}\) the two induced boundary cycles have opposite
fundamental classes. Hence we can choose a finite chain \(b_T\) on \(T\) with
the indicated boundary and form the sum
\[
 \partial b_T=-(\partial y_C)|_T-(\partial y_{C'})|_T,\qquad
 y=\sum_C y_C+\sum_T b_T .
\]
All the labels on a lift of a gluing torus coincide. Thus \(y\) has the
required property. Moreover, \(\partial y=0\) and the local degree at an
interior point of each piece is one.

Now let \(z_0\) be the sum of the terms of \(z\) meeting \(W\). This sum is
finite by local finiteness. Since all the other simplices retract into \(Y\),
we have
\[
 c_0=r_*z_0,\qquad \iota_*w_0=r_*(z-z_0),\qquad
 \partial c_0=-\iota_*\partial w_0 .
\]
For any \(x\in\operatorname{int}W\) the retraction is the identity near this
point and \(r^{-1}(x)=\{x\}\). Hence \(c_0\) represents \([W,Y]\). Since
\(\iota_*\) takes distinct simplices to distinct simplices and
\(\iota_*(-\partial w_0)=\partial c_0\) is finite, \(y_0=-\partial w_0\) is
also finite. It represents the boundary of \([W,Y]\) and therefore represents
\([Y]\).

We can thus choose a finite chain \(e\in C_4(Y)\) such that
\(\partial e=y_0-y\). Setting
\[
 c=c_0-\iota_*e,\qquad w=w_0+e
\]
we obtain \eqref{eq:chainsplit}. The relative class of \(c\) is unchanged.
\end{proof}

Let \(\alpha,a\) be the cocycles in Lemma~\ref{lem:compatible} and set
\(\omega=\Alt(\alpha\smile\alpha)\). The prism operator for the homotopy
between \(M\xrightarrow{r}W\hookrightarrow M\) and \(\id_M\) has norm at most
\(k+1\) in degree \(k\). It therefore extends to the completed chains.
Moreover, \(\Alt(c_i\smile c_i)|_W-\omega\) is the coboundary of a bounded
cochain, so its value on the cycle \(r_*z\) is zero. By \eqref{eq:chainsplit}
we obtain
\begin{equation}\label{eq:two-terms}
 \pair{u_i^2}z=\pair{\omega}c+\pair{\omega|_Y}w,\qquad
 \omega|_Y=E_\eta\Alt(a\smile a).
\end{equation}
The two chains on the right have nonzero boundaries. We must therefore use the
same representative \(\omega\) in both terms.

\subsection{The finite term and the fiber periods}\label{sub:finite-term}
Let \(B\) be the intersection matrix given by \eqref{eq:intersection} and
\(t=(t_C)_C\) the column vector defined in \eqref{eq:weights}.

\begin{proposition}\label{pr:periods}
There is a column vector \(x=(x_C)_C\) such that
\begin{equation}\label{eq:fiber}
              Bx=t,\qquad \pair{\omega}c=x^{\mathsf T}t .
\end{equation}
\end{proposition}
\begin{proof}
To find an ordinary primitive on the compact core, remove from \(X\) the
fifteen double points of the boundary divisor and denote the complement by
\(X^\circ\). Excision gives \(H_2(X^\circ)\cong H_2(X)\). The curves \(D_C\)
generate \(H_2(X)\). In fact, for any \(s\in S_0\) the two ruling classes are
\([X_s]+[E_s]\) and \([Z_s]+[E_s]\), and the other generators are the three
exceptional curves.

Since a cycle in \(M\) is disjoint from every \(D_C\), its intersection number
with each of these curves is zero. By the nondegeneracy of the intersection
form of \(X\) we obtain
\[
 \operatorname{im}\bigl(H_2(M)\longrightarrow H_2(X^\circ)\bigr)
 =0 .
\]
Since the curves \(D_C^\circ\) are disjoint closed submanifolds of the
complement of the double points, the Thom isomorphism and the exact sequence
of the pair give
\[
 \bigoplus_C H_1(D_C^\circ)\ \cong\
 H_3(X^\circ,M)\xrightarrow{\ \partial\ }H_2(M)\longrightarrow0 .
\]
Each punctured curve has first homology generated by peripheral circles. The
boundary map takes each such circle to its normal circle bundle, isotopic to a
gluing torus. Hence these tori generate \(H_2(W)\cong H_2(M)\).

Since all the labels on each lifted torus coincide, the restriction of
\(\alpha\) to each gluing torus vanishes. By the universal coefficient theorem
we have
\[
 [\alpha]_{\rm ord}=0\in H^2(W;\R),\qquad
 \alpha=\delta Q,\qquad Q=\Alt Q\in C^1(W;\R).
\]
Here we may take the alternation of the primitive since \(\Alt\alpha=\alpha\).
The cochain \(Q\) need not be bounded, and we shall use it only on finite
chains.

Let \(\mu_{C,p}\) be the positively oriented fiber of \(Y_C\) over
\(p\in Q_C\) and set \(r_C(p)=Q(\mu_{C,p})\). The restriction of \(Q\) to a
fiber is closed. For any path from \(p\) to \(p'\) orient the cylinder \(Z\)
over this path by taking the path direction first and the fiber direction
second. Each of its two shuffle triangles has a vertical edge. Hence
\[
 r_C(p')-r_C(p)=\pair Q{\partial Z}=\pair{\alpha}Z=0 .
\]
Denote this common value by \(r_C\).

Let \(s_C:Q_C\to Y_C\) be the section used to define \(y_C\). For \(C'\sim C\)
let \(\ell_{CC'}\) be the positive boundary of the disk removed at
\(D_C\cap D_{C'}\). Denote by \(m_{CC'}\) the winding number of \(s_C\) along
this loop in a normal frame over the disk. In the angular coordinates on
\(T_{CC'}\) we have
\[
 (s_C)_*[\ell_{CC'}]=[\mu_{C'}]+m_{CC'}[\mu_C],\qquad
 \sum_{C'\sim C}m_{CC'}=\deg N_{D_C/X}=D_C^2=-1 .
\]
The sum of the winding numbers counts the signed zeros of an extension of the
section over the three disks. The boundary of \(Q_C\) runs opposite to each
\(\ell_{CC'}\). By \eqref{eq:compatible}, \(s_C^*\alpha=t_C\bar\gamma_C\).
Since \(Q\) is closed on each torus, we obtain from \eqref{eq:pants}
\[
 \begin{aligned}
 t_C&=\pair{\alpha}{(s_C)_*q_C}
     =\pair{Q}{(s_C)_*\partial q_C}\\
    &=-\sum_{C'\sim C}(r_{C'}+m_{CC'}r_C)
     =r_C-\sum_{C'\sim C}r_{C'} .
 \end{aligned}
\]
Setting \(x_C=-r_C\), we obtain \(Bx=t\).

To compute the finite term, set \(U=\Alt(Q\smile\alpha)\). Then
\(\delta U=\omega\) and the restriction of \(U\) to each gluing torus
vanishes. By the definition of the boundary cycle we have
\[
 \pair{\omega}c=\pair U y=-\sum_C\pair U{l\times q_C}.
\]
We evaluate \(U\) on a tetrahedron \(\sigma\). Write \(Q_{km}\) for the value
on its ordered edge \(km\) and \(\alpha_{\widehat k}\) for the value on the
face opposite \(k\), with the remaining vertices in their given order.
Grouping the \(4!\) permutations by their first two entries, we get
\begin{equation}\label{eq:edge-sum}
 U(\sigma)=\frac1{12}\sum_{k=0}^3(-1)^k R_k\alpha_{\widehat k},
 \qquad R_k=\sum_{m\ne k}Q_{km}.
\end{equation}
In fact, bringing \(k\) to the first place gives the sign \((-1)^k\). Since
\(\alpha\) is alternating, the signs from permuting the last three vertices
cancel. Each ordered edge occurs twice.

For a triangle \(\tau\) of \(q_C\) let \(\sigma_j\) be the shuffle of
\(l\times\tau\) with vertical edge \(j,j+1\). This edge goes once around the
positive fiber, so \(Q_{j,j+1}=r_C\). As its two endpoints have the same
label, we have
\[
 \alpha_{\widehat k}=
 \begin{cases}
  t_C\bar\gamma_C(\tau)& k=j,j+1,\\
  0&\text{otherwise}.
 \end{cases}
\]
Moreover, for either of the remaining vertices \(m\) we have
\[
 0=\delta Q(j,j+1,m)=Q_{j+1,m}-Q_{jm}+r_C .
\]
Since \(Q_{j+1,j}=-r_C\), it follows that \(R_j-R_{j+1}=2r_C+r_C+r_C=4r_C\).
Taking account of the signs of the three shuffles, we obtain from
\eqref{eq:edge-sum}
\[
 U(\sigma_j)=\frac{(-1)^j}3 r_Ct_C\bar\gamma_C(\tau),\qquad
 \sum_{j=0}^2(-1)^j U(\sigma_j)=r_Ct_C\bar\gamma_C(\tau).
\]
Summing over all the triangles and using \eqref{eq:pants}, we obtain
\[
 \pair{\omega}c=-\sum_C r_Ct_C=x^{\mathsf T}t .\qedhere
\]
\end{proof}

\section{The summable term and the five-point bound}\label{sec:tree}

In this section, we shall show that the second term in the pairing
vanishes. Since \(\partial w=-y\), adding a bounded coboundary to the
cocycle in \eqref{eq:two-terms} may change this term. We shall use the
two properties of \(y\) given in Lemma~\ref{lem:prescribed}. In fact,
the labels of each tetrahedron lie in one star, on which the first
correction vanishes. Moreover, two of the labels coincide, so that
the alternating primitive obtained below also vanishes on the tetrahedron.

\subsection{Cutting three paths with the same marks}
Let \([s,t]_T\) denote the geodesic segment in \(T\) joining \(s,t\).
For any vertex \(v\) and any midpoint or other vertex \(s\), we denote
by \(\pi_v(s)\) the first midpoint of \([v,s]_T\) as we go from \(v\)
to the other endpoint. Given a bounded alternating \(2\)-cocycle \(a\)
on \(S\), we follow \cite[proof of Theorem~4.1]{BBFIPP} and set
\[
 a_v=\pi_v^*a,\qquad \Lambda a=\sum_v a_v .
\]
For any three midpoints \(s_0,s_1,s_2\), let \(m\) be their
\emph{median}, i.e.,
\[
 \{m\}=[s_0,s_1]_T\cap[s_1,s_2]_T\cap[s_2,s_0]_T.
\]
Note that the projections of the three midpoints at \(v\) are distinct
if and only if \(v\) separates them. Thus only the term corresponding
to the median can be nonzero. If the midpoints lie on a segment or two
of them coincide, all the terms vanish. It follows that
\(\|\Lambda a\|_\infty\le\|a\|_\infty\). Moreover,
\(\delta\Lambda a=\sum_v\delta a_v=0\), since in taking the coboundary
we need only consider the medians of the four faces.

To compare the two cocycles, let \(u_0=s,\ldots,u_d=t\) be the
successive midpoints along the segment, including the two endpoints. Set
\[
       P_a(s,t)=\sum_{\ell=0}^{d-1}a(s,u_\ell,u_{\ell+1}),\qquad
       |P_a(s,t)|\le (d-1)_+\norm a_\infty ,
\]
where \((x)_+=\max(x,0)\) and each edge has length one. Fix \(o\in S\)
and set \(f(s,t)=a(o,s,t)\). By the cocycle identity, \(\delta f=a\).
Substituting this in the above sum, we get
\[
 P_a(s,t)=\sum_{\ell=0}^{d-1}f(u_\ell,u_{\ell+1})-f(s,t),\qquad
 P_a(t,s)=-P_a(s,t).
\]
Now take the sum along the three sides of a triangle in the tree.
On each arm, every pair of consecutive midpoints occurs twice in
opposite orders. If the median is a branching vertex \(v\), there
remain three pairs, one for each pair of arms. Their contribution is
\(\delta f(\pi_v s_0,\pi_v s_1,\pi_v s_2)=a_v(s_0,s_1,s_2)\).
If the median is a midpoint, all the pairs cancel. In either case
we obtain
\begin{equation}\label{eq:telescope}
                     \delta P_a=\Lambda a-a .
\end{equation}

Note that \(P_a\) need not be bounded. Hence it does not follow
from \eqref{eq:telescope} that \(a\) and \(\Lambda a\) represent the
same class in bounded cohomology. For our purpose it suffices to
show that their cup squares, after alternation, have the same value
on \(w\). The estimate above depends on the length of the segment.
We shall divide the segment into shorter ones in such a way that
the cancellations on the common arms still hold.

Let \(0<p\le1\) and set \(q=1-p\). Mark each midpoint independently
with probability \(p\). We denote by \(\mathcal U\) the set of marked
midpoints and by \(\Prob\) and \(\E\) the corresponding probability
and expectation \cite[Ch.~9]{LeGall}. For any given set of arguments
we need only consider the marks in the finite subtree spanned by them.

\begin{figure}[htbp]
\centering
\includegraphics{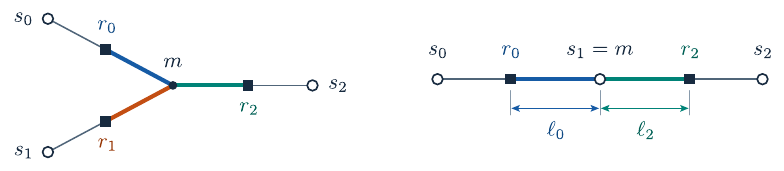}
\caption{The thick colored segments have lengths \(\ell_i=d(m,r_i)\).
The squares indicate the first marks seen from the median \(m\).
On the left \(m\) is a branching vertex. On the right \(s_1=m\)
is unmarked, so \(r_1=m\) and \(\ell_1=0\). Marking this midpoint
gives \(r_0=r_1=r_2=m\).}
\label{fig:five-median}
\end{figure}

Let \([s,t]\) denote a formal oriented pair, where \([s,s]=0\) and
\([s,t]=-[t,s]\). By cutting \([s,t]_T\) at all its marked interior
midpoints, we obtain a finite number of segments. We call the ordered
pair of endpoints of each segment a \emph{block} and denote the sum
of these blocks by \(R_{\mathcal U}[s,t]\). Extending \(R_{\mathcal U}\)
and \(P_a\) by linearity, we set
\[
      F_{\mathcal U}^a(s,t)=P_a(R_{\mathcal U}[s,t]),\qquad
      F_p^a=\E[F_{\mathcal U}^a].
\]
For any triple \((s_0,s_1,s_2)\) with median \(m\), let \(r_i\) be
the first marked midpoint on the closed segment from \(m\) to \(s_i\).
If there is no such midpoint, we take \(r_i=s_i\). Since we use the
same marks on all three sides, only the blocks joining \(r_0,r_1,r_2\)
can remain after cancellation (see Figure~\ref{fig:five-median}).

\begin{lemma}\label{lem:cuts}
Using a common marking on the three paths gives
\[
 R_{\mathcal U}\partial[s_0s_1s_2]=\partial[r_0r_1r_2],\qquad
 \delta F_p^a(s_0,s_1,s_2)=(\Lambda a)(s_0,s_1,s_2)-\E[a(r_0,r_1,r_2)] .
\]
In particular,
\[
 \|\delta F_p^a\|_\infty\le2\|a\|_\infty,\qquad
 \delta F_p^a\longrightarrow\Lambda a-a
                 \quad\text{pointwise as }p\downarrow0 .
\]
\end{lemma}
\begin{proof}
In the boundary \([s_1,s_2]-[s_0,s_2]+[s_0,s_1]\), each arm is
traversed twice in opposite directions. On the part of the arm
between \(r_i\) and \(s_i\) the two subdivisions agree, so that the
corresponding blocks cancel. Write
\([u,v,w]_\partial=[u,v]+[v,w]+[w,u]\).
If the three endpoints are distinct, the remaining sum is given by
\[
\begin{array}{ll}
 \text{branching vertex }m
     &[r_0,r_1,r_2]_\partial,\\
 \text{marked midpoint }m
     &0 \quad(r_0=r_1=r_2=m),\\
 \text{unmarked midpoint }m=s_1
     &[r_0,m]+[m,r_2]+[r_2,r_0].
\end{array}
\]
In the last case the three points are collinear. By a cyclic
permutation we may assume that the second point lies between the
other two. The segment joining the latter passes through \(m\)
without being cut there. If two points coincide, the boundary
vanishes both before and after cutting. This proves the first equality.

Set \(s=(s_0,s_1,s_2)\) and \(r=(r_0,r_1,r_2)\). If the median is
a branching vertex, replacing each endpoint by the first mark on
its arm does not change its projection at the median. In all other
cases \(\Lambda a\) vanishes on both triples. Hence
\(\Lambda a(r)=\Lambda a(s)\). From the first equality and
\eqref{eq:telescope}, we have
\[
 \delta F_{\mathcal U}^a(s)=P_a(R_{\mathcal U}\partial[s_0s_1s_2])
      =\delta P_a(r)=\Lambda a(s)-a(r).
\]
By taking expectations, we obtain the second equality and the
estimate. Suppose that the subtree spanned by the three points
contains \(N\) midpoints. With probability \((1-p)^N\) none of
them is marked, in which case \(r=s\). It follows that
\[
  |\E[a(r)]-a(s)|\le2\|a\|_\infty\bigl(1-(1-p)^N\bigr)\longrightarrow0 .\qedhere
\]
\end{proof}

\subsection{A bounded cochain for the cup-product error}
We shall construct a bounded primitive of \(\delta F_p^a\smile b\),
for any bounded alternating \(2\)-cocycle \(b\). The cochain
\(F_p^a\smile b\) is a primitive, but the estimate for it still
depends on the length of the path. We can use the cancellation in
the preceding lemma by choosing a primitive of the second factor
on each block. More precisely, for \(I=[u,v]\), set
\[
 h_I(s,t)=\tfrac12\bigl(b(u,s,t)+b(v,s,t)\bigr),\qquad
 \delta h_I=b,\qquad \|h_I\|_\infty\le\|b\|_\infty .
\]
Since \(h_{[v,u]}=h_{[u,v]}\) and \(P_a\) is antisymmetric, we can
extend \(\Phi(I)=P_a(I)h_I\) by linearity to sums of oriented pairs.
For a given set of marks \(\mathcal U\), we thus associate a
\(1\)-cochain to each triple. Set
\[
 D_{ijk}=\Phi\bigl(R_{\mathcal U}\partial[s_i s_j s_k]\bigr),\qquad
 L_{\mathcal U}(s_0,s_1,s_2,s_3)=D_{012}(s_2,s_3),\qquad L_p=\E[L_{\mathcal U}].
\]

\begin{lemma}\label{lem:blocks}
For invariant \(a,b\), the cochain \(L_p\) is invariant, vanishes
on every \(S_v^4\), and satisfies
\[
 \delta L_p=\delta F_p^a\smile b,\qquad
 \|L_p\|_\infty\le\frac6p\,\|a\|_\infty\|b\|_\infty .
\]
\end{lemma}
\begin{proof}
From \(\partial^2=0\) and the above formula for \(\delta h_I\), we have
\[
 D_{123}-D_{023}+D_{013}=D_{012},\qquad
 \delta D_{012}=(\delta F_{\mathcal U}^a)(s_0,s_1,s_2)\,b .
\]
For simplicity we write \(D_{ijk}(l,m)\) for \(D_{ijk}(s_l,s_m)\).
By applying the first equality to the first three faces and then
using the second equality, we get
\[
 \begin{aligned}
 (\delta L_{\mathcal U})(s_0,\ldots,s_4)
   &=(D_{123}-D_{023}+D_{013})(3,4)-D_{012}(2,4)+D_{012}(2,3)\\
   &=(\delta D_{012})(s_2,s_3,s_4)
     =(\delta F_{\mathcal U}^a\smile b)(s_0,\ldots,s_4).
 \end{aligned}
\]
Taking expectations gives the required identity. By the invariance
of the two cocycles, translating the points and the marks together
leaves the value of the cochain unchanged. Since the distribution
of \(\mathcal U\) is \(\Gamma_Y\)-invariant, so is the expectation.
Moreover, any two distinct midpoints in the same star are consecutive.
Thus \(P_a=0\) on each of the corresponding blocks, and
\(L_{\mathcal U}\) vanishes on the star.

It remains to estimate the norm. By Lemma~\ref{lem:cuts}, we have
\(D_{012}=\Phi(\partial[r_0r_1r_2])\). Setting \(r_3=r_0\) and
\(\ell_i=d(m,r_i)\), we obtain from the estimates for the two
factors of each summand
\[
 |L_{\mathcal U}|\le\|a\|_\infty\|b\|_\infty
 \sum_{i=0}^2(d(r_i,r_{i+1})-1)_+
 \le 2\|a\|_\infty\|b\|_\infty\sum_{i=0}^2\ell_i .
\]
The successive midpoints on an arm are at distances
\(1/2,3/2,\ldots\) from the median if it is a branching vertex,
and at distances \(0,1,\ldots\) if it is a midpoint. In either
case, if \(\ell_i>k\) for an integer \(k\ge0\), the arm has length
greater than \(k\) and none of its first \(k\) midpoints is marked.
Hence \(\Prob(\ell_i>k)\le q^k\). By summing these inequalities
and taking expectations in the preceding estimate, we get
\[
 \E[\ell_i]\le\sum_{k\ge0}\Prob(\ell_i>k)\le\frac1p,\qquad
 \|L_p\|_\infty\le\frac6p\,\|a\|_\infty\|b\|_\infty .\qedhere
\]
\end{proof}

\subsection{Projecting the square}\label{sub:replacement}
We can now compare the values of the two cup squares. For any
bounded invariant cochain \(G\) on \(S\) and any summable chain
\(w'\) in \(Y\), we write
\(\pair{G}{w'}_\eta=\pair{E_\eta G}{w'}\).

\begin{lemma}\label{lem:replace}
Let \(a\) be a bounded invariant alternating \(2\)-cocycle on \(S\)
and let \(\lambda=\Lambda a\). For \(w\) as in
Lemma~\ref{lem:prescribed},
\begin{equation}\label{eq:project-square}
 \pair{\Alt(a\smile a)}w_\eta
       =\pair{\Alt(\lambda\smile\lambda)}w_\eta .
\end{equation}
\end{lemma}
\begin{proof}
Set \(b=\lambda+a\). If we reverse the order of the five points,
we interchange the two triples in the cup product and reverse
the order in each triple. Since the permutation of the five points
is even and the two changes of sign cancel, we have
\(\Alt(\lambda\smile a)=\Alt(a\smile\lambda)\). Hence
\[
 \Alt(\lambda\smile\lambda-a\smile a)=\Alt((\lambda-a)\smile b).
\]
For each fixed \(0<p\le1\), the cochain \(L_p\) is bounded and
vanishes on \(S_v^4\) for every vertex by Lemma~\ref{lem:blocks}.
Since the labels of each tetrahedron of \(y\) belong to one star,
we obtain
\[
 \pair{\Alt(\delta F_p^a\smile b)}w_\eta
 =\pair{\Alt L_p}{\partial w}_\eta
 =-\pair{\Alt L_p}y_\eta=0 .
\]
To pass to the limit in the first term, it suffices to bound
\(\delta L_p\) independently of \(p\). In fact, by Lemma~\ref{lem:cuts},
we have
\[
 \delta F_p^a\smile b\longrightarrow(\lambda-a)\smile b
 \quad\text{pointwise},\qquad
 \|\delta F_p^a\smile b\|_\infty\le 4\|a\|_\infty^2 .
\]
Writing \(w=\sum_\sigma t_\sigma\sigma\), we see that the absolute
value of each summand, after alternation, is at most
\(4\|a\|_\infty^2|t_\sigma|\). Since the chain is summable, we can
let \(p\downarrow0\) under the sum by dominated convergence.
This proves \eqref{eq:project-square}.
\end{proof}

\subsection{A primitive for the projected square}\label{sub:local-square}
We now take for \(a\) the cocycle given by Lemma~\ref{lem:compatible}.
From the formula for its restriction to each star, we see that
the summands of \(\lambda=\Lambda a\) are given by
\[
 a_v=t_{C(v)}\pi_v^*\gamma_v,\qquad
 \|a_v\|_\infty\le\tfrac12 .
\]

\begin{lemma}\label{lem:tree-square}
There is a bounded invariant alternating \(3\)-cochain \(K\) on \(S\)
such that
\begin{equation}\label{eq:K}
 \delta K=\Alt(\lambda\smile\lambda),\qquad \|K\|_\infty\le\tfrac13 .
\end{equation}
\end{lemma}
\begin{proof}
For \(v\ne v'\), the segment joining the two vertices determines
a midpoint adjacent to the first vertex. In the expansion of
\(\lambda\smile\lambda\) over ordered pairs of vertices, we use
this midpoint to obtain a primitive of the first factor whenever
\(v\ne v'\). Namely, we set
\[
 h_{v,v'}(s,t)=a_v(\pi_v(v'),s,t),\qquad
 H=\sum_{v\ne v'} h_{v,v'}\smile a_{v'} .
\]
For a summand to be nonzero, the three points in each factor must
have distinct projections at the corresponding vertex. Considering
first the second factor and then the first, we have
\[
 \begin{aligned}
 a_{v'}(s_1,s_2,s_3)\ne0 &\ \Longrightarrow\
       v'=\operatorname{med}(s_1,s_2,s_3),\\
 h_{v,v'}(s_0,s_1)\ne0 &\ \Longrightarrow\
       v=\operatorname{med}(v',s_0,s_1).
 \end{aligned}
\]
Thus the last three arguments determine the second vertex, and
then the first two arguments determine the first vertex. In
particular, at most one ordered pair contributes to the sum.

Since \(g\pi_v(s)=\pi_{gv}(gs)\), each \(g\in\Gamma_Y\) permutes the
summands of \(H\). Moreover, by the cocycle identity we have
\(\delta h_{v,v'}=a_v\) and \(\delta a_{v'}=0\). It follows that
\[
 \|H\|_\infty\le\tfrac14,\qquad
 \delta H=\sum_{v\ne v'}a_v\smile a_{v'}
          =\lambda\smile\lambda-\sum_v a_v\smile a_v .
\]
Here we may take the coboundary term by term, since only finitely
many summands occur on the faces of any given tuple.

It remains to consider the terms for which the two vertices
coincide. At a given vertex \(v\) the corresponding term is either
zero or the pullback of \(\gamma\smile\gamma\) by \(\kappa_v\pi_v\).
For the alternation of the latter we use the primitive of Burger
and Monod \cite[proof of Proposition~1.4, pp.~35--36]{BM}. Since
they use \(\Or\) and we take \(\gamma=\Or/2\), we have to divide
their primitive by four. We recall the calculation, as we shall
also need the value of the alternating square. More precisely,
we shall find a bounded \(\mathrm{PSL}_2(\R)\)-invariant cochain
\(J\) on \((S^1)^4\) such that
\[
 \delta J=\Alt(\gamma\smile\gamma),\qquad
 \gamma=\Or/2,\qquad \|J\|_\infty\le1/12 .
\]
Let \(\operatorname{Li}_2(t)=\sum_{\ell\ge1}t^\ell/\ell^2\) be the
dilogarithm. Set
\[
 R(t)=\frac6{\pi^2}\left(\operatorname{Li}_2(t)
                         +\tfrac12\log t\log(1-t)\right),\quad 0<t<1.
\]
With this normalization the identities for the Rogers dilogarithm
\cite[Theorem~A]{Kir} take the form
\begin{align*}
 R(t)+R(1-t)&=1,\\
 R(u)+R(v)&=R(uv)+R\left(\frac{u(1-v)}{1-uv}\right)
                     +R\left(\frac{v(1-u)}{1-uv}\right).
\end{align*}
By differentiating \(R\), we get
\(-3\bigl(\log(1-t)/t+\log(t)/(1-t)\bigr)/\pi^2>0\).
Since \(R(0^+)=0\), the first identity gives \(R(1^-)=1\).
Thus the normalized dilogarithm takes values between zero and one.

Let \(A,B,C,D\) be four distinct points in positive cyclic order
on the real projective line. Set
\[
 r=\frac{(B-A)(D-C)}{(C-A)(D-B)},\qquad
 J(A,B,C,D)=\frac{1/2-R(r)}6 .
\]
If one of the points is at infinity, we take the limit in the
formula for the cross ratio. A cyclic permutation by one place
replaces \(r\) by \(1-r\). By the first identity above, this
changes the sign of the cochain. Hence we can extend it by
alternation to all quadruples, taking the value zero whenever two
points coincide. By the invariance of the cross ratio under
\(\mathrm{PSL}_2(\R)\) and the bounds for the dilogarithm, the
cochain is invariant and \(\norm J_\infty\le1/12\).

By applying a transformation in \(\mathrm{PSL}_2(\R)\), we may
assume that five points in positive cyclic order are given by
\((\infty,0,x,y,1)\), where \(0<x<y<1\). Set \(u=x/y\) and
\(v=(1-y)/(1-x)\). Deleting one point at a time, we obtain the
five cross ratios
\((r_0,\ldots,r_4)=(uv,v,1-y,1-x,1-u)\).
Since \(1-uv=(y-x)/(y(1-x))\), the last two arguments on the
right hand side of the five-term identity are \(x,1-y\).
Using the two identities above, we get
\begin{align*}
 \sum_{j=0}^4(-1)^jR(r_j)
  &=R(uv)-R(v)+R(1-y)-R(1-x)+R(1-u)\\
  &=R(u)-R(x)-R(1-x)+R(1-u)=0 .
\end{align*}
It follows that \(\delta J=1/12\) on this five-tuple.

To compute \(\Alt(\gamma\smile\gamma)\) on the same five-tuple,
fix the common vertex of the two triples and number the other
vertices \(1,2,3,4\) in cyclic order starting just after it.
Interchanging the two vertices of either pair changes both the
sign of the permutation and the sign of the corresponding
orientation. We may therefore take the vertices of each pair in
increasing order. The sign is then that of the shuffle which
brings the first pair to the front. Each of the following six
choices accounts for four permutations.
\[
 \begin{array}{c|rrrrrr}
 \text{first pair}&12&13&14&23&24&34\\ \hline
 \text{sign}&+&-&+&+&-&+
 \end{array}
\]
A cyclic permutation of the five vertices is even. Thus the five
choices of the common vertex give the same sum. Since
\(\gamma=\Or/2\), we obtain
\begin{equation}\label{eq:six-signs}
 \Alt(\gamma\smile\gamma)(\infty,0,x,y,1)
   =\frac{5\cdot4}{5!}\,\frac{1-1+1+1-1+1}{4}
   =\frac1{12}=\delta J(\infty,0,x,y,1).
\end{equation}
By alternation, \(\delta J=\Alt(\gamma\smile\gamma)\) holds for
any five points, and both sides vanish if two points coincide.

Set \(J_v=(\kappa_v\pi_v)^*J\). In order that this cochain be
nonzero on a quadruple, the four points must lie in distinct
directions at \(v\). In particular, the first three points already
determine \(v\) as their median. Hence at most one term contributes
to the sum of these pullbacks. Since \(t_{C(v)}^2=t_{C(v)}\), we set
\[
 K=\Alt H+\sum_v t_{C(v)}J_v,\qquad
 \|K\|_\infty\le\tfrac14+\tfrac1{12}=\tfrac13 .
\]
Here we take the cross ratio on the ideal circle of the universal
cover of each pair of pants. A change of lift acts on this circle
by an element of \(\mathrm{PSL}_2(\R)\). Hence
\(J_{gv}(gs_0,\ldots,gs_3)=J_v(s_0,\ldots,s_3)\), and \(K\) is
invariant. Combining the two calculations, we obtain
\[
 \delta K=\Alt\left(\lambda\smile\lambda-\sum_v a_v\smile a_v\right)
                +\sum_v\Alt(a_v\smile a_v)
          =\Alt(\lambda\smile\lambda).\qedhere
\]
\end{proof}

\begin{proposition}\label{pr:boundary-value}
For \(\omega\) and \(w\) in \eqref{eq:two-terms}, we have
\(\pair{\omega|_Y}w=0\).
\end{proposition}
\begin{proof}
By Lemmas~\ref{lem:replace} and \ref{lem:tree-square}, we have
\[
 \pair{\omega|_Y}w
  =\pair{\Alt(\lambda\smile\lambda)}w_\eta
  =\pair{K}{\partial w}_\eta=-\pair{K}y_\eta=0 .
\]
The last equality follows from the fact that \(K\) is alternating
and two of the labels of each tetrahedron of \(y\) coincide.
\end{proof}

\subsection{Evaluating the square}
\begin{proof}[Proof of Theorem~\ref{th:five}]
Let \(z\) be any summable locally finite fundamental cycle. From
\eqref{eq:two-terms}, \eqref{eq:fiber} and
Proposition~\ref{pr:boundary-value}, we have
\[
             \pair{u_i^2}z=x^{\mathsf T}t,\qquad Bx=t .
\]
To compute \(x^{\mathsf T}t\), it suffices to find one solution
\(x^0\) of \(Bx^0=t\). We take \(x_C^0=1/2\) if
\(i\in C\) and \(x_C^0=1/6\) otherwise. Of the three pairs
disjoint from \(C\), none contains \(i\) in the first case,
whereas two contain \(i\) in the second. Hence
\[
 (Bx^0)_C=
 \begin{cases}
  -1/2+3(1/6)=0 & i\in C,\\
  -1/6+2(1/2)+1/6=1 & i\notin C .
 \end{cases}
\]
Since \(B\) is symmetric and there are exactly six pairs which
do not contain \(i\), we obtain
\begin{equation}\label{eq:pair-values}
 \pair{u_i^2}z=x^{\mathsf T}Bx^0=(Bx)^{\mathsf T}x^0
              =t^{\mathsf T}x^0=6\cdot\tfrac16=1 .
\end{equation}

To estimate the norm, we use the circle cocycle \(c_i\) defined
in \eqref{eq:nielsen}. We may change the representative here since
we are evaluating the class on the summable cycle \(z\). By
\eqref{eq:six-signs}, the alternating square takes the values
\(\pm1/12\) if the five images of the vertices on the circle are
distinct, and vanishes if two of them coincide. Thus
\[
  1=\pair{\Alt(c_i\smile c_i)}z
    \le\|\Alt(c_i\smile c_i)\|_\infty\|z\|_1
    \le\tfrac1{12}\|z\|_1 .
\]
Taking the infimum over all such \(z\) and using Lemma~\ref{lem:finite},
we get \(12\le V\le L_5<\infty\).
\end{proof}

\section{Ordered and unordered quotients}\label{sec:quot}

We first show that the definitions of the two orbifold simplicial
volumes are independent of the choice of the manifold cover.
Let us consider an \(m\)-sheeted covering \(r:\widehat X\to X\) of oriented manifolds,
with the induced orientation on the covering manifold. For any
singular simplex \(\sigma\) with first vertex \(v_0\), define its transfer by
\[
 T_r(\sigma)=\sum_{y\in r^{-1}(\sigma(v_0))}\widetilde\sigma_y,\qquad
 r\widetilde\sigma_y=\sigma,\quad\widetilde\sigma_y(v_0)=y .
\]
Restricting the lifts of a simplex to any one face, we get all
the lifts of this face, each occurring once. Thus \(T_r\) is a chain
map (see \cite[\S3.G]{Hatcher}). By considering the local orientations we have
\(T_r[X]=[\widehat X]\) and \(r_*[\widehat X]=m[X]\). For any fundamental cycle \(z\) of \(X\) and any
fundamental cycle \(\widehat z\) of \(\widehat X\), we have
\[
 \|T_r z\|_1\le m\|z\|_1,\qquad
 \|m^{-1}r_*\widehat z\|_1\le m^{-1}\|\widehat z\|_1 .
\]
Since \(r\) is a finite covering, both chains on the left are locally
finite. Moreover, for the lifted metric the length of the image of
a line segment is unchanged by lifting. Hence the same inequalities
hold with the same Lipschitz bound on the simplices. Taking infima
gives multiplicativity by \(m\) for both simplicial volumes.

Now let \(N_i\to\mathcal O\) be two manifold covers of degrees \(q_i\) and let \(Z\)
be a connected component of their orbifold fiber product. Then
\(Z\) is a manifold and covers each \(N_i\) with some degree \(s_i\).
From the above calculation we get
\[
 \frac{\|N_i\|_{\lfv}}{q_i}
 =\frac{\|Z\|_{\lfv}}{s_iq_i}\quad(i=1,2),\qquad s_1q_1=s_2q_2 .
\]
This proves the assertion for the locally finite simplicial volume.
The proof for the Lipschitz simplicial volume is the same.

\begin{proposition}\label{pr:quot}
For \(V=\|M\|_{\lfv}\), the locally finite simplicial volumes are
\[
\begin{array}{l@{\qquad}c@{\qquad}c}
\toprule
\textnormal{moduli space}&\textnormal{coarse space}&\textnormal{effective orbifold}\\
\midrule
 \M_{0,5}       & V&V\\
 \M_{0,[5]}     & 0&V/120\\
 \M_{1,2}       & 0&V/24\\
 \M_{1,[2]}     & 0&V/24\\
\bottomrule
\end{array}
\]
\end{proposition}
\begin{proof}
Denote by \(\rho\) the action of \(G=\operatorname{Mod}_{1,2}\) on \(\T_{1,2}\) and set \(G_0=\operatorname{PMod}_{1,2}\). The
hyperelliptic involution \(\iota\) interchanges the two punctures and
generates \(\ker\rho\) (see \cite[\S12.1, p.~344]{FM}, \cite[\S3.4, pp.~246--247]{Schneps}). Since \([G:G_0]=2\), we have
\[
 G=G_0\langle\iota\rangle,\qquad \rho(G)=\rho(G_0).
\]
In particular, the two moduli spaces obtained by ordering or
disregarding the order of the punctures are the same as effective
orbifolds.

Label the four branch values on the quotient sphere by \(1,\ldots,4\) and
the common image of the punctures by \(5\). Taking the quotient by
\(\iota\) gives an identification of \(\T_{1,2}\) with \(\T_{0,5}\)
(see \cite[Corollary~1.2(2)]{BS}). Under this identification we have, as in \cite[\S3.4, p.~247]{Schneps},
\[
 \rho(G)=\{h\in\operatorname{Mod}_{0,5}:h(5)=5\}.
\]
In fact, the monodromy of the double covering about the five
points is given by \((1,1,1,1,0)\) in \((\Z/2)^5\). Any mapping class fixing \(5\)
preserves the monodromy and has two lifts differing by \(\iota\).
Conversely, a change of marking on the torus leaves the isomorphism
class of the sphere with its four unordered branch values and its
distinguished fifth point unchanged. Thus at each point of the
Teichm\"uller space the induced map agrees with some element of
the stabilizer of the fifth point. This stabilizer is countable.
By the Baire category theorem one of the closed sets of coincidence
has nonempty interior. Since both maps are holomorphic, they agree
everywhere.

Note that the action of \(\mathfrak S_5\) on \(M\) is faithful. In fact, if a
permutation in the kernel sent \(i\) to a different label \(j\),
the forgetful map \(f_j\) would factor through \(f_i\), contrary to
\eqref{eq:openprod}. Denote by \(\mathfrak S_4\) the stabilizer of \(5\). The inclusions
\(1\le\mathfrak S_4\le\mathfrak S_5\) give the following orbifold coverings
\[
 M \xrightarrow{\ 24\ } \M_{1,2}\cong\M_{1,[2]}
   \xrightarrow{\ 5\ } \M_{0,[5]} .
\]
Dividing by the corresponding degrees, we obtain the last column
of the table.

We next compute the simplicial volumes of the coarse spaces.
Set \(X_k=M/\mathfrak S_k\) for \(k=4,5\). The two elliptic moduli spaces have the same
coarse space \(X_4\). For the computation we use another description
of this space due to Schneps \cite[\S3.4, pp.~249--250]{Schneps}. Given \((E,P_1,P_2)\), take \(P_1\) as the
origin. The involution considered above is then \(p\mapsto P_2-p\). This time
we take the quotient by \(p\mapsto-p\), which fixes the origin. Order the
three nonzero points of order two. On \(E/\{\pm1\}\) choose the coordinate
\(x\) taking the origin to \(\infty\) and the first two of these points
to \(0,1\). Denoting the image of the third by \(\lambda\), we have
\[
 E_\lambda:\ y^2=x(x-1)(x-\lambda),\qquad
 \mu=x(P_2),\qquad (\lambda,\mu)\in P\times\C .
\]
The projection to \((\lambda,x)\) is the quotient by \(y\mapsto-y\). Hence \((\lambda,\mu)\)
determines the isomorphism class continuously, even for
\(\mu\in\{0,1,\lambda\}\). In particular, the second parameter here can be a branch
value, whereas the fifth point in the preceding construction
never is.

Conversely, we can order the three nonzero points of order two
locally on \(\T_{1,2}\). The normalized coordinates then vary continuously.
Changing this order gives the \(\mathfrak S_3\)-action generated by
\[
 (\lambda,\mu)\longmapsto(1-\lambda,1-\mu),\qquad
 (\lambda,\mu)\longmapsto(1/\lambda,\mu/\lambda).
\]
Thus \(X_4\cong(P\times\C)/\mathfrak S_3\). Write \(q_k:M\to X_k\) for the quotient maps.
The arrows give the generic fiber sizes.
\begin{equation}\label{eq:quotmaps}
 P\times\C\xrightarrow[\,|\mathfrak S_3|=6\,]{a}
 X_4\xrightarrow[{\, [\mathfrak S_5:\mathfrak S_4]=5\,}]{b}X_5,
 \qquad b\circ q_4=q_5 .
\end{equation}
Both maps are proper. Indeed, \(a\) is a finite group quotient and
\(b^{-1}(K)=q_4(q_5^{-1}(K))\) for compact \(K\subset X_5\).

Denote the free locus of \(H\) on \(Z\) by \(Z_H^{\mathrm{free}}\)
and the smooth locus of \(X_4\) by \(X_4^{\mathrm{reg}}\). Put
\[
 \begin{aligned}
 D_a&=\{(\lambda,\mu)\in P\times\C:\mu(\mu-1)(\mu-\lambda)=0\},\\
 U_a&=X_4^{\mathrm{reg}}\cap a\bigl((P\times\C)_{\mathfrak S_3}^{\mathrm{free}}
                         \setminus D_a\bigr),\qquad
 U_b=q_5(M_{\mathfrak S_5}^{\mathrm{free}}).
 \end{aligned}
\]
Since \(\mathfrak S_3\) acts faithfully on the \(\lambda\)-coordinate
and \(\mathfrak S_5\) acts faithfully on \(M\), both free loci are dense and open.
The quotient maps are open and \(D_a\) is \(\mathfrak S_3\)-invariant.
Thus \(U_a\) and \(U_b\) are dense open sets over which the fibers have
sizes \(6\) and \(5\), respectively.

On \(a^{-1}(U_a)\) a local holomorphic square root gives
\[
 t^2=\mu(\mu-1)(\mu-\lambda),\qquad
 a(\lambda,\mu)=[E_\lambda,\infty,(\mu,t)]=[E_\lambda,\infty,(\mu,-t)].
\]
Freeness makes this holomorphic classifying map locally injective,
hence locally biholomorphic over \(U_a\).
For each point of \(q_5^{-1}(U_b)\) take a neighborhood \(U\)
disjoint from its nontrivial translates. This gives the biholomorphism
\[
 b|_{q_4(U)}=(q_5|_U)\circ(q_4|_U)^{-1}:q_4(U)\xrightarrow{\ \cong\ }q_5(U).
\]
For \(f:X\to X'\) equal to \(a\) or \(b\) and \(w\in U_f\),
\[
 \det\nolimits_{\R}(\dd f_z)=|\det\nolimits_{\C}(\dd f_z)|^2>0
 \;(z\in f^{-1}(w)),\qquad
 d=\deg f=\sum_{z\in f^{-1}(w)}\deg_z f=\# f^{-1}(w).
\]
Excision at the finite fiber gives \((f_*[X])_w=d[X']_w\) in local
homology. By the local normalization of the fundamental class
\cite[Proposition~2.5 and Remark~2.6]{Ji},
\begin{equation}\label{eq:coarse-degree}
 f_*[X]=d[X'],\qquad d\|X'\|_{\lfv}=\|f_*[X]\|_1\le\|X\|_{\lfv}.
\end{equation}
The shuffle product of fundamental cycles of \(P\) and \(\C\) is a
representative of \([P\times\C]\). It is locally finite, since the two
projections of a compact set are compact. Each pair of triangles
gives six simplices in the product. By \(\|P\|_{\lfv}=2\) (see \cite[Example~4.1]{HL}) and \(\|\C\|_{\lfv}=0\)
(see \cite[Corollary~2.15]{Ji}), we obtain
\[
 0\le30\|X_5\|_{\lfv}\le6\|X_4\|_{\lfv}
 \le\|P\times\C\|_{\lfv}
 \le6\|P\|_{\lfv}\|\C\|_{\lfv}=0 .\qedhere
\]
\end{proof}

\begin{proof}[Proof of Corollary~\ref{th:classification}]
It follows from Theorem~\ref{th:five} and Proposition~\ref{pr:quot} that the assertion
holds for \((0,5)\) and \((1,2)\). Applying Ji's theorem \cite[Theorem~6.1]{Ji} to torsion-free
subgroups of finite index in the full and the pure mapping class
groups, we obtain manifold covers of simplicial volume zero in
all the vanishing cases. In the three remaining cases we can take
a finite cover which is a hyperbolic surface of finite area. Its
simplicial volume is positive and finite by \cite[Example~4.1]{HL}.

For the coarse space \(X\) of \(\mathcal O\), we have \(\|X\|_{\lfv}\le\|\mathcal O\|_{\lfv,\orb}\) by \cite[p.~421]{Ji}. Thus we need
only consider the three surface cases. Ji \cite[Remark~6.7]{Ji} proved the vanishing
for \((1,0)\) and \((1,1)\). For \((0,4)\), permutations of the four points act
on the cross ratio through \(\mathfrak S_3\). The quotient of the sphere is
again a sphere, and we need only delete one point since \(0,1,\infty\)
form a single orbit. Hence
\[
 \|\M_{0,4}\|_{\lfv}=\|P\|_{\lfv}=2,\qquad
 \|\M_{0,[4]}\|_{\lfv}=\|P/\mathfrak S_3\|_{\lfv}
                       =\|\C\|_{\lfv}=0 .\qedhere
\]
\end{proof}

\section{Minimal-dimensional models for subgroups of \texorpdfstring{\(\Out(F_r)\)}{Out(Fr)}}\label{sec:outer}

Let \(r\ge3\) and set \(d=2r-3\). We recall the construction of a finite
classifying space for a torsion-free subgroup of finite index in
the outer automorphism group. Consider the space of marked finite
connected metric graphs of rank \(r\) and total length one, up to
isometry preserving the marking. We require that each vertex have
valence at least three. This space is called outer space.

By collapsing the separating edges we obtain reduced outer space.
Retracting this space onto its spine, Culler and Vogtmann \cite[pp.~91--95]{CV} obtained a contractible simplicial
complex \(X_r\) of dimension \(d\). Both deformations are \(\Out(F_r)\)-equivariant.
The action on \(X_r\) has finite stabilizers and finitely many simplex
orbits. Hence only finitely many simplices meet a given vertex,
and the action is proper. In particular, any torsion-free subgroup
\(\Gamma\le\Out(F_r)\) of finite index acts freely and cocompactly on \(X_r\). After
subdivision, we see that
\[
 K=\Gamma\backslash X_r\simeq B\Gamma
 \quad\text{is a finite polyhedron of dimension }d .
\]

For any manifold \(N\simeq B\Gamma\), the universal cover is contractible
and the group acts properly on it by deck transformations. By the
obstructor dimension estimate of Bestvina, Kapovich and Kleiner
and their computation using the subgroup
\((F_2)^{2r-4}\rtimes F_2\le\Out(F_r)\) (see \cite[Theorem~1, Remark~11 and pp.~233--234]{BKK}), we have
\begin{equation}\label{eq:dimlower}
 \dim N\ge\operatorname{obdim}\Gamma
        =\operatorname{obdim}\Out(F_r)=4r-6=2d .
\end{equation}
Here the first equality follows from the quasi-isometry invariance
of the obstructor dimension. To construct a manifold of the above
dimension we use the following special case of the thickening
theorem \cite[Definition~3 and Theorem~8(1)]{Bokor}. We give a proof in order to describe the inclusion
of the boundary.

\begin{figure}[htbp]
\centering
\includegraphics{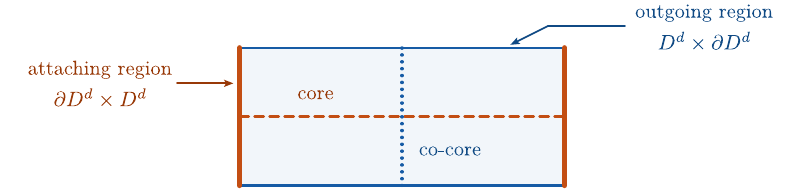}
\caption{A slice of a \(d\)-handle. The thick orange sides attach to
\(\partial N_0\). The blue edges lie in \(\partial W\). The core is
\(D^d\times\{0\}\) and the co-core is \(\{0\}\times D^d\).}
\label{fig:handle}
\end{figure}

\begin{lemma}\label{lem:thicken}
Every finite connected \(d\)-dimensional polyhedron \(K\), \(d\ge3\),
admits a compact connected orientable smooth \(2d\)-manifold
\(W\simeq K\) with nonempty connected boundary such that
\(\pi_1(\partial W)\to\pi_1(W)\) is an isomorphism.
\end{lemma}
\begin{proof}
Take a triangulation of \(K\) and let \(L=K^{(d-1)}\). We first construct a
thickening of \(L\). Set \(k=d-1\) and \(n=2d\). Then
\[
 n\ge\max\{6,2k+1,k+3\},\qquad n-k-1=d .
\]
Thus we can apply Wall's thickening theorem to a constant map
\(L\to D^{2d}\) (see \cite[Definition~4.1 and Lemma~4.4]{NNP}). We obtain a compact smooth domain \(N_0\subset\operatorname{int}D^{2d}\) together with
a homotopy equivalence \(j:L\to N_0\). In particular, \(TN_0\cong\mathbf1^{2d}\).
It follows from \cite[Lemma~4.5]{NNP} that the inclusion \(i:\partial N_0\hookrightarrow N_0\) is \(d\)-connected.
Thus
\[
 \partial N_0\ \text{is connected},\qquad
 i_*:\pi_s(\partial N_0)\xrightarrow{\ \cong\ }\pi_s(N_0)
       \quad(1\le s<d).
\]

For each \(d\)-simplex \(\sigma\), let \(a_\sigma:S^{d-1}\to L\) be its attaching map. By the
above isomorphism we can choose
\[
 e_\sigma:S^{d-1}\to\partial N_0,\qquad
 i\circ e_\sigma\simeq j\circ a_\sigma .
\]
Since \(2(d-1)<2d-1=\dim\partial N_0\), by general position we may take the maps \(e_\sigma\) to be
smooth embeddings with pairwise disjoint images.

We claim that the normal bundle \(\nu_\sigma\) of \(e_\sigma\) is trivial. In fact,
it is an oriented bundle of rank \(d\) and, on adding the normal
line of the boundary, we have
\[
 \nu_\sigma\oplus\mathbf1^d
 \cong\nu_\sigma\oplus TS^{d-1}\oplus\mathbf1
 \cong e_\sigma^*(TN_0|_{\partial N_0})
 \cong\mathbf1^{2d}.
\]
Thus the normal bundle is stably trivial. For \(\ell\ge d\) the homotopy
exact sequence of the fibration \(\mathrm{SO}(\ell)\to\mathrm{SO}(\ell+1)\to S^\ell\) gives
\[
 \underbrace{\pi_{d-1}(S^\ell)}_{0}
 \longrightarrow\pi_{d-2}(\mathrm{SO}(\ell))
 \longrightarrow\pi_{d-2}(\mathrm{SO}(\ell+1))
 \longrightarrow\underbrace{\pi_{d-2}(S^\ell)}_{0}.
\]
It follows that stabilization is injective on the group of clutching
classes. Hence the class of the normal bundle in \(\pi_{d-2}(\mathrm{SO}(d))\) is zero.
Choosing a framing of each normal bundle, we obtain disjoint
tubular embeddings \(\widehat e_\sigma:S^{d-1}\times D^d\hookrightarrow\partial N_0\).

Attach a \(d\)-handle along each \(\widehat e_\sigma\), orient the handles compatibly
with \(N_0\) and round the corners. By contracting the second factor
of each handle pair we get
\[
 \begin{aligned}
 W&=N_0\cup_{\bigsqcup\widehat e_\sigma}
            \bigsqcup_{\dim\sigma=d}(D^d\times D^d)\\
  &\simeq N_0\cup_{\{i\circ e_\sigma\}}\bigsqcup_{\dim\sigma=d}D^d
   \simeq L\cup_{\{a_\sigma\}}\bigsqcup_{\dim\sigma=d}D^d=K .
 \end{aligned}
\]
Here the attaching inclusions are cofibrations, so the adjunction
spaces compute homotopy pushouts. The second homotopy equivalence
follows from \(i\circ e_\sigma\simeq j\circ a_\sigma\) and the homotopy equivalence \(j\).

It remains to consider the boundary. Denote by \(A\) the complement
of the interiors of the attaching regions in \(\partial N_0\). The complement
of the attaching spheres retracts onto \(A\). Since the codimension
of each sphere is \(d\ge3\), we can deform paths and homotopies of paths
off these spheres by general position. Hence \(A\) is connected and
\(\pi_1(A)\to\pi_1(\partial N_0)\) is an isomorphism.

Each handle adds a copy of \(D^d\times S^{d-1}\) along \(S^{d-1}\times S^{d-1}\) (see Figure~\ref{fig:handle}).
Since the new piece and its intersection with the old boundary
are simply connected, \(\partial W\) is connected and van Kampen's theorem
gives \(\pi_1(A)\cong\pi_1(\partial W)\).

\begin{samepage}
In the following commutative diagram the left vertical arrow is
an isomorphism, as it factors through \(\pi_1(\partial N_0)\) by two isomorphisms.
The lower horizontal arrow is also an isomorphism since the
handles have index \(d\ge3\).
\[
\begin{array}{ccc}
 \pi_1(A)&\xrightarrow{\ \cong\ }&\pi_1(\partial W)\\
 \mathllap{\scriptstyle\cong\,}\big\downarrow &&\big\downarrow\\
 \pi_1(N_0)&\xrightarrow{\ \cong\ }&\pi_1(W)
\end{array}
\]
Thus the inclusion induces \(\pi_1(\partial W)\cong\pi_1(W)\).\qedhere
\end{samepage}
\end{proof}

\begin{proof}[Proof of Theorem~\ref{th:outer}]
Applying Lemma~\ref{lem:thicken} to \(K=\Gamma\backslash X_r\), we obtain a compact manifold
with boundary as in the lemma. Set \(N=\operatorname{int}W\). By the collar neighborhood theorem and \eqref{eq:dimlower},
we have
\[
 N\simeq W\simeq K\simeq B\Gamma,\qquad 2d\le n_\Gamma\le\dim N=2d.
\]
Since \(K\) is a finite polyhedron with \(\dim K=d\le2d-2\) and the homomorphism
\(\pi_1(\partial W)\to\pi_1(W)\) is an isomorphism, it follows from Ji's vanishing criterion
\cite[Proposition~4.4]{Ji} that
\[
       0\le\|\Gamma\|_{\mathrm{Ji}}\le\|N\|_{\lfv}=0 .\qedhere
\]
\end{proof}

Our construction gives a proper action of \(\Gamma\) on \(\widetilde N\).
Ji also asks whether \(\|\Gamma\backslash W'\|_{\lfv}=0\) for
\emph{every} contractible manifold \(W'\) on which the full group
\(\Out(F_r)\) acts properly \cite[p.~433]{Ji}.

\medskip
\begin{samepage}
\noindent\textbf{Acknowledgments.}
Xueyuan Wan is supported by the National Key R\&D Program of China (Grant No.~2024YFA1013200) and the National Natural Science Foundation of China (Grant No.~12671100).

\nopagebreak[4]
\noindent\textbf{AI Declaration}: The authors used ChatGPT as an auxiliary tool in this work. The authors verified and completed all mathematical arguments and take full responsibility for the content of this paper.
\end{samepage}


\begin{thebibliography}{99}

\bibitem{Azagra}
D.~Azagra, J.~Ferrera, F.~L\'opez-Mesas, and Y.~Rangel,
\emph{Smooth approximation of Lipschitz functions on Riemannian manifolds},
J. Math. Anal. Appl. \textbf{326} (2007), no.~2, 1370--1378.

\bibitem{BS}
F.~Benirschke and C.~A.~Serv\'an,
\emph{Isometric embeddings of Teichm\"uller spaces are covering constructions},
Adv. Math. \textbf{452} (2024), Paper No.~109817.

\bibitem{BKK}
M.~Bestvina, M.~Kapovich, and B.~Kleiner,
\emph{Van Kampen's embedding obstruction for discrete groups},
Invent. Math. \textbf{150} (2002), no.~2, 219--235.

\bibitem{Bokor}
I.~Bokor, D.~Crowley, S.~Friedl, F.~Hebestreit, D.~Kasprowski, M.~Land,
and J.~Nicholson, \emph{Connected sum decompositions of high-dimensional
manifolds}, 2019--20 MATRIX Annals, MATRIX Book Ser., vol.~4, Springer,
Cham, 2021, pp.~5--30.

\bibitem{BBFIPP}
M.~Bucher, M.~Burger, R.~Frigerio, A.~Iozzi, C.~Pagliantini, and M.~B.~Pozzetti,
\emph{Isometric embeddings in bounded cohomology},
J. Topol. Anal. \textbf{6} (2014), no.~1, 1--25.

\bibitem{BM}
M.~Burger and N.~Monod,
\emph{On and around the bounded cohomology of \(\mathrm{SL}_2\)},
Rigidity in dynamics and geometry (Cambridge, 2000), Springer, Berlin,
2002, pp.~19--37.

\bibitem{Nielsen}
M.~Bustamante, R.~Jim\'enez Rolland, and I.~Morales,
\emph{The Euler class of infinite-type surface bundles},
preprint, arXiv:2509.21093 (2025).

\bibitem{CO}
J.-L.~Clerc and B.~{\O}rsted, \emph{The Gromov norm of the Kaehler class and the Maslov index},
Asian J. Math. \textbf{7} (2003), no.~2, 269--296.
\emph{Corrigendum}, Asian J. Math. \textbf{8} (2004), no.~3, 391--394.

\bibitem{CS}
D.~C.~Cohen and A.~I.~Suciu, \emph{The boundary manifold of a complex line arrangement},
Groups, homotopy and configuration spaces (N.~Iwase, T.~Kohno, R.~Levi,
D.~Tamaki, and J.~Wu, eds.), Geom. Topol. Monogr., vol.~13,
Geom. Topol. Publ., Coventry, 2008, pp.~105--146.

\bibitem{CV}
M.~Culler and K.~Vogtmann, \emph{Moduli of graphs and automorphisms of free groups},
Invent. Math. \textbf{84} (1986), no.~1, 91--119.

\bibitem{DT}
A.~Domic and D.~Toledo, \emph{The Gromov norm of the K\"ahler class of symmetric domains},
Math. Ann. \textbf{276} (1987), no.~3, 425--432.

\bibitem{EK}
C.~J.~Earle and I.~Kra, \emph{On sections of some holomorphic families of
closed Riemann surfaces}, Acta Math. \textbf{137} (1976), 49--79.

\bibitem{FM}
B.~Farb and D.~Margalit, \emph{A primer on mapping class groups},
Princeton Math. Ser., vol.~49, Princeton Univ. Press, Princeton, NJ, 2012.

\bibitem{Gromov}
M.~Gromov, \emph{Volume and bounded cohomology},
Inst. Hautes \'Etudes Sci. Publ. Math. (1982), no.~56, 5--99.

\bibitem{Hamen}
U.~Hamenst\"adt, \emph{Teichm\"uller theory},
Moduli spaces of Riemann surfaces (B.~Farb, R.~Hain, and E.~Looijenga, eds.),
IAS/Park City Math. Ser., vol.~20, Amer. Math. Soc., Providence, RI,
2013, pp.~45--108.

\bibitem{Hatcher}
A.~Hatcher, \emph{Algebraic topology}, Cambridge Univ. Press, Cambridge, 2002.

\bibitem{HLclosed}
N.~Heuer and C.~L\"oh, \emph{The spectrum of simplicial volume},
Invent. Math. \textbf{223} (2021), no.~1, 103--148.

\bibitem{HL}
N.~Heuer and C.~L\"oh, \emph{The spectrum of simplicial volume of non-compact manifolds},
Geom. Dedicata \textbf{215} (2021), 243--253.

\bibitem{Ji}
L.~Ji, \emph{Simplicial volume of moduli spaces of Riemann surfaces},
J. Differential Geom. \textbf{90} (2012), no.~3, 413--437.

\bibitem{Keel}
S.~Keel, \emph{Intersection theory of moduli space of stable \(n\)-pointed
curves of genus zero}, Trans. Amer. Math. Soc. \textbf{330} (1992), no.~2,
545--574.

\bibitem{Kir}
A.~N.~Kirillov, \emph{Dilogarithm identities},
Progr. Theoret. Phys. Suppl. (1995), no.~118, 61--142.

\bibitem{Knudsen}
F.~F.~Knudsen, \emph{The projectivity of the moduli space of stable curves. II.
The stacks \(M_{g,n}\)}, Math. Scand. \textbf{52} (1983), no.~2, 161--199.

\bibitem{LeGall}
J.-F.~Le Gall, \emph{Measure theory, probability, and stochastic processes},
Grad. Texts in Math., vol.~295, Springer, Cham, 2022.

\bibitem{LS}
C.~L\"oh and R.~Sauer, \emph{Degree theorems and Lipschitz simplicial volume for
nonpositively curved manifolds of finite volume},
J. Topol. \textbf{2} (2009), no.~1, 193--225.

\bibitem{McMJ}
C.~T.~McMullen, \emph{Entropy on Riemann surfaces and the Jacobians of finite covers},
Comment. Math. Helv. \textbf{88} (2013), no.~4, 953--964.

\bibitem{McM}
C.~T.~McMullen, \emph{The moduli space of Riemann surfaces is K\"ahler hyperbolic},
Ann. of Math. (2) \textbf{151} (2000), no.~1, 327--357.

\bibitem{NNP}
C.~Nagy, J.~Nicholson, and M.~Powell,
\emph{Generalised doubles and simple homotopy types of high dimensional manifolds},
preprint, arXiv:2409.03082 (2024).

\bibitem{RoydenS}
H.~L.~Royden, \emph{The Ahlfors--Schwarz lemma in several complex variables},
Comment. Math. Helv. \textbf{55} (1980), no.~4, 547--558.

\bibitem{RoydenT}
H.~L.~Royden, \emph{Automorphisms and isometries of Teichm\"uller space},
Advances in the theory of Riemann surfaces (Proc. Conf., Stony Brook, NY, 1969)
(L.~V.~Ahlfors, L.~Bers, H.~M.~Farkas, R.~C.~Gunning, I.~Kra, and
H.~E.~Rauch, eds.), Ann. of Math. Stud., vol.~66, Princeton Univ. Press,
Princeton, NJ, 1971, pp.~369--383.

\bibitem{Schneps}
L.~Schneps, \emph{Special loci in moduli spaces of curves},
Galois groups and fundamental groups (L.~Schneps, ed.),
Math. Sci. Res. Inst. Publ., vol.~41, Cambridge Univ. Press, Cambridge,
2003, pp.~217--275.

\bibitem{Scott}
P.~Scott, \emph{The geometries of 3-manifolds},
Bull. London Math. Soc. \textbf{15} (1983), no.~5, 401--487.

\bibitem{Tappu}
C.~Tappu, \emph{A moduli space of marked hyperbolic structures for big surfaces},
preprint, \href{https://arxiv.org/abs/2311.01551v1}{arXiv:2311.01551v1} (2023).

\end{thebibliography}
\end{document}